\documentclass[11pt]{article}
\usepackage{amsmath,amssymb,amsthm}
\newtheorem{remark}{Remark}
\usepackage[hidelinks]{hyperref}
\usepackage{xcolor}

\def\eps{\varepsilon}
\newtheorem{theorem}{Theorem}[section]
\newtheorem{lemma}[theorem]{Lemma}
\newtheorem{proposition}[theorem]{Proposition}

\title{On the quasineutral limit of the Vlasov--Poisson system}
\author{%
  D. Bian\thanks{%
    Beijing Institute of Technology,
    School of Mathematics and Statistics,
    5 Zhongguancun South Street,
    Haidian District,
    Beijing 100081,
    China.
    Email: \texttt{biandongfen@bit.edu.cn}%
  }%
  \and
  E. Grenier\thanks{%
    Academy of Mathematics and Systems Science,
    Chinese Academy of Sciences,
    No.~55 Zhongguancun East Road,
    Haidian District,
    Beijing 100190,
    China.
    Email: \texttt{emmanuelgrenier@amss.ac.cn}%
  }%
}
\date{}

\begin{document}
\maketitle

\begin{abstract}
We study the quasineutral limit of the one-dimensional periodic
Vlasov--Poisson system with a fixed neutralizing background.
We first justify the linearized limit and describe the plasma
oscillations. For the nonlinear problem, we establish local
well-posedness of the quasineutral limit
and prove convergence in weighted $L^2$ for ill-prepared data after
an oscillatory translation in velocity. Through an explicit example, we prove that the convergence may not hold in $H^\sigma$ for $\sigma > 1/2$.
\end{abstract}


\section{Introduction}


Let $x\in\mathbb T=\mathbb R/(2\pi\mathbb Z)$ and $v\in\mathbb R$.
For $\varepsilon>0$, the one-dimensional Vlasov--Poisson system with a
fixed neutralizing background of density one reads
\begin{equation}\label{eq:vp}
\begin{aligned}
& \partial_t f_\varepsilon+v\partial_x f_\varepsilon
-\partial_xV_\varepsilon\,\partial_v f_\varepsilon=0,
\\
& -\varepsilon\partial_{xx}V_\varepsilon = \rho_\varepsilon-1,
\qquad \rho_\varepsilon=\int_{\mathbb R}f_\varepsilon\,dv .
\end{aligned}
\end{equation}
This system describes the motion of electrons over a background of fixed ions of constant density \(1\), under the electric field created by the electrons themselves and by the fixed ions. In these equations, \(f_\varepsilon\) is the distribution of the electrons, \(\rho_\varepsilon\) their density, and \(V_\varepsilon\) the electrostatic potential.

To ensure neutrality, we consider distributions \(f_\varepsilon\) of total mass \(2\pi\). 
The potential is determined up to an additive constant. We therefore assume that \(V_\varepsilon\) has zero spatial mean.
The electric field is defined by $E_\varepsilon=-\partial_x V_\varepsilon$.

The change of variables $(x,v,t)\mapsto (x/\sqrt{\eps},v,t/\sqrt{\eps})$
leaves \eqref{eq:vp} invariant, except that it changes \(\varepsilon\) into \(1\) and the torus of period \(2\pi\) into the torus of period \(2\pi\varepsilon^{-1/2}\). In other words, the quasineutral limit amounts to studying solutions of the Vlasov--Poisson system with \(\varepsilon=1\) that are periodic with period \(2\pi\varepsilon^{-1/2}\) over times of order \(\varepsilon^{-1/2}\). 
The case of solutions defined on the whole space is linked to Landau damping, and we will see that several features of Landau damping are central to the study of the quasineutral limit.

Let us begin by describing the physics of the model. Let \(k\) denote
the Fourier variable associated with \(x\). The Vlasov--Poisson system
combines terms of order one, such as the transport term
\(v\partial_x f_\varepsilon\), whose Fourier multiplier is of size
\(|k|\), with terms of order minus one, namely the electrostatic force, whose size is
\((\varepsilon |k|)^{-1}\). The ratio between the transport term and
the electrostatic term is therefore controlled by
\[
a=\varepsilon |k|^2.
\]
Equivalently, the plasma behavior changes depending on whether it is
observed at length scales smaller or larger than the Debye length
\[
\delta=\sqrt{\varepsilon}.
\]
When \(a\) is large, transport dominates the electrostatic force. When \(a\ll1\),
the dynamics are different and are dominated by the electric field.
A key feature of this regime is the emergence of plasma oscillations
with frequency approximately \(\eps^{-1/2}\).
These plasma oscillations also appear in classical Landau damping, where very low spatial frequencies oscillate at temporal frequencies close to $\pm 1$, as indicated by the
Langmuir dispersion relation. 

These oscillations can be seen from the identity
\[
\varepsilon\partial_{tt}E_\varepsilon+E_\varepsilon
  =\partial_x\left(\int_{\mathbb R} f_\varepsilon(t,x,v)\,v^2\,\mathrm{d}v
-\frac{\varepsilon}{2}(E_\varepsilon)^2\right)
\]
and were described in detail by Grenier in~\cite{Grenier1996}.

One of the main difficulties in studying the quasineutral limit is that
the plasma behaves differently at frequencies much larger or much
smaller than \(\varepsilon^{-1/2}\). One therefore needs energy
estimates that capture the different behaviors of different frequency
ranges.

An early result in this direction was obtained by Grenier
\cite{Grenier1997}. He used pseudodifferential energy estimates with
a symbol depending on the parameter \(a\). This approach, however,
applies only to a restricted class of initial data, of waterbag type.

In this paper, we construct an energy based on the transform \(W_a\) that yields uniform
control in both regimes \(a\ll1\) and \(a\gg1\). This energy is built
from left eigenforms that diagonalize the linearized dynamics, giving
a spectral description in the spirit of van Kampen, Case and Morrison 
\cite{VanKampen,Case,Morrison1994,Morrison2000}. For each nonzero spatial Fourier mode \(k\), we compute the
dispersion relation, construct and invert the transform defined by
the left eigenforms, and use this spectral representation to establish
energy estimates that are uniform in \(a\) for the linearized
Vlasov--Poisson system.
The search for left eigenforms is inspired by the work of Besse \cite{Besse2} and by the symmetrization
of the Vlasov--Poisson system by Després \cite{Despres2014}.

The energy constructed above yields estimates for the system linearized
around a homogeneous equilibrium that are uniform in \(\varepsilon\).
It therefore provides a framework for studying the quasineutral limit
of the linearized system. At \(a=0\), the same energy controls the
limiting quasineutral system. This control yields short-time existence
of regular solutions to the limit system at Sobolev regularity.
Taking the oscillations of the electric field into account,
we can then
treat ill-prepared initial data and justify the quasineutral limit for
ill-prepared data in small time.

\medskip

The ill-prepared case then reveals an interesting new resonance phenomenon.
Consider first an electron with bounded velocity. Its velocity
oscillates at frequency $\varepsilon^{-1/2}$ with an amplitude
of order one, whereas its position oscillates with an amplitude
of order $\sqrt{\varepsilon}$. These oscillations can be taken
into account by an explicit time-dependent translation in
velocity, as in~\cite{Grenier1996}.

Let us now consider an electron with very large velocity.
Along its trajectory, a traveling wave of the form
\[
 \frac{1}{\sqrt{\varepsilon}}
 \exp\left(ikx\pm\frac{it}{\sqrt{\varepsilon}}\right)
\]
has instantaneous frequency
\[
 kv\pm\frac{1}{\sqrt{\varepsilon}}.
\]
Consequently, particles with velocities close to
\[
 v=\pm\frac{1}{k\sqrt{\varepsilon}},
 \qquad k=1,2,3,\ldots,
\]
may remain in phase with one of the traveling components of
the electric field and strongly interact with the wave.
The interaction between particles and waves traveling at
nearly the same velocity is also at the origin of Landau
damping.

Since the number of particles with such large velocities is
small, one may expect these resonances to have little influence
on the electric field and on the distribution function in
suitable integral norms. However, they may have a considerable
effect on the derivatives of the distribution function.

In Section~\ref{sec:ill-data}, we justify the quasineutral
limit for ill-prepared initial data in a weighted $L^2$ space,
after an explicit oscillatory translation in velocity. The
error is of order $\sqrt{\varepsilon}$.
In Section~\ref{sec:strong-concentration}, we show that even
for smooth initial data this convergence cannot in general
be extended to $H^1$. 

More precisely, we give an example of
a standing plasma wave for which the dynamics of particles
near the resonant velocities $\pm\varepsilon^{-1/2}$ is
governed, to leading order and in suitable variables, by
the equation of a pendulum. The presence of a hyperbolic
equilibrium leads to an exponential concentration in the
space variable at fixed velocity. As a consequence, the
$H^\sigma$ norm of the distribution function tends to
infinity as $\varepsilon$ tends to zero, for every
$\sigma>1/2$ and every fixed sufficiently small positive
time. This divergence persists after the oscillatory
translation in velocity.

\medskip

We now give a brief review of the literature most closely related to the
quasineutral limit considered here.
Han-Kwan and Rousset \cite{HanKwanRousset2016} justified the quasineutral limit for the ionic
Vlasov--Poisson system with massless thermalized electrons. They treated
Sobolev data whose velocity profiles satisfy a Penrose stability
condition and also established well-posedness for the limiting equation.
Their model involves the screened Poisson coupling
\[
  V_\varepsilon-\varepsilon^2\Delta V_\varepsilon
  =\rho_\varepsilon-1,
  \qquad
  \rho_\varepsilon=\int_{\mathbb{R}^d} f_\varepsilon\,dv.
\]
The additional term $V_\eps$ reduces the electric-field response to
density perturbations at wavelengths large compared with the Debye
length, relative to the fixed-background model considered here.

Han-Kwan and Iacobelli studied related ionic models using Wasserstein
stability estimates. In one dimension, they proved convergence for
measure-valued data sufficiently close to an analytic profile, without
requiring uniform analytic regularity of the approximating data. They
subsequently extended this approach to two and three space dimensions,
proving convergence for sufficiently small, possibly rough perturbations
of analytic data
\cite{HanKwanIacobelli2017,HanKwanIacobelliHigher2017}.

More recently, Gagnebin, Iacobelli, Rege, and Rossi in \cite{GagnebinIacobelliRegeRossi2025} studied the
quasi\-neutral limit for the relativistic Vlasov--Maxwell system in an
analytic framework. They obtained uniform-in-\(\varepsilon\) local
estimates and, after filtering the fast oscillations, proved strong
convergence to a limiting electron magnetohydrodynamics system.

\medskip

We now present the main results of this paper. We use
$$
\delta=\sqrt\varepsilon,
\qquad
\theta= \frac{t}{\delta}.
$$
For a distribution $h$ we write
\[
 (\rho_h,j_h,p_h)=\int_{\mathbb R}(1,v,v^2)h\,dv,\qquad
 \langle q\rangle_x=\frac1{2\pi}\int_{\mathbb T}q\,dx,\qquad
 J_h=j_h-\langle j_h\rangle_x .
\]
In particular, $p_h$ is the second moment in velocity of the distribution function $h$.
We define $\langle v\rangle=(1+v^2)^{1/2}$.



\subsection*{The linearized problem}


We consider a nonnegative homogeneous equilibrium $f_0$ of mass one.
We denote its mean velocity by 
$$
\bar v=\int v f_0(v)\,dv.
$$ 
We assume that $f_0$ has a unique maximum point $u$ and that
\begin{equation}\label{eq:single-peak}
 f_0'(v)>0\quad(v<u),\qquad f_0'(v)<0\quad(v>u).
\end{equation}
For estimates of order $s$ we assume that $f_0$
is of class $C^{\max(2,s+1)}$ and that $f_0$ and its derivatives
through this order are $O(\langle v\rangle^{-p})$ for some $p>10$. These decay
assumptions include both rapidly decreasing and algebraic profiles.

The linearized system, which we also call the frozen system, reads
\begin{equation}\label{eq:linearized}
 \partial_t f+v\partial_x f-\partial_x V\,f_0'=0,\qquad
 -\varepsilon\partial_{xx}V=\rho_f,\qquad E=-\partial_x V .
\end{equation}
Here $f$ is a perturbation of zero total mass. The first two moment equations give
\begin{equation}\label{eq:linear-osc}
 \varepsilon\partial_{xt}V=J_f,\qquad
 \varepsilon\partial_{tt}V+V=-p_f+\langle p_f\rangle_x .
\end{equation}
The limiting distribution $g$ and potential $U$ satisfy
\begin{equation}\label{eqg}
 \partial_tg+v\partial_xg-f_0'\partial_xU=0,\qquad
 U=-p_g+\langle p_g\rangle_x,\qquad \rho_g=J_g=0 .
\end{equation}
To impose the two constraints we project the initial perturbation
$f_{\rm in}$ onto the space of admissible data. We define
\begin{equation}\label{eq:short-constrained-data}
 g_{\rm in}=f_{\rm in}
   +f_0'(v)\Bigl((v-2\bar v)\rho_{f_{\rm in}}+J_{f_{\rm in}}\Bigr).
\end{equation}
Even when the initial data of $f$ and $g$ are close, the field may oscillate with an
amplitude of order one. With $D_t=\partial_t+\bar v\partial_x$,
we define the potential corrector by
\begin{equation}\label{eq:short-oscillating-potential}
 \begin{aligned}
 &V_{\rm osc}(t,x+\bar vt)=A(x)\cos\theta+B_1(x)\sin\theta,\\
 &A=(V-U)(0),\qquad B_1=\delta D_t(V-U)(0).
 \end{aligned}
\end{equation}
The two amplitudes are determined by the initial data through
\eqref{eq:linear-osc} and \eqref{eqg}.

We use the kinetic space
\[
 m(v)=-\frac{f_0'(v)}{v-u},\qquad m(u)=-f_0''(u),\qquad
 \mathcal H=L^2(\mathbb R,m^{-1}\,dv).
\]
For an integer
$s\ge0$ and a real number $r$, we write
\[
 \|h\|_{H^s_r}^2=\sum_{i+j\le s}
    \iint\langle v\rangle^{2r}|\partial_x^i\partial_v^j h|^2\,dv\,dx,
 \qquad L^2_r=H^0_r .
\]
We also use $L^2_r$ in the velocity variable alone when $x$ is fixed.
In the linear estimates $w(v)=\langle v\rangle$, so that
$H_w^s=H^s_1$ and $L^2_w=L^2_1$.

\begin{theorem}[Uniform linear estimate and quasineutral limit]\label{thm:intro-linear}
We fix an integer $s\ge0$ and a time $T>0$. We use the notation
\[
 \|h\|_{H_x^s\mathcal H}^2
   =\sum_{i=0}^s\int_{\mathbb T}\int_{\mathbb R}
       \frac{|\partial_x^i h(x,v)|^2}{m(v)}\,dv\,dx .
\]
Under the assumptions above, the solution of \eqref{eq:linearized}
with initial value $f_{\rm in}$ satisfies
\begin{align*}
 &\sup_{0\le t\le T}\left(\|f(t)\|_{H_w^s}^2
                      +\varepsilon\|E(t)\|_{H_x^s}^2\right)\\
 &\qquad\le C_{s,T}\left(\|f_{\rm in}\|_{H_w^s}^2+
        \|f_{\rm in}\|_{H_x^s\mathcal H}^2+
                      \varepsilon\|E(0)\|_{H_x^s}^2\right)
\end{align*}
whenever the right-hand side is finite. If, in addition,
\[
 M_s=\|g_{\rm in}\|_{H_x^{s+3}\mathcal H}
        +\|A\|_{H_x^{s+3}}+\|B_1\|_{H_x^{s+3}}<\infty ,
\]
then
\begin{equation}\label{eq:short-filtered-limit}
 \sup_{0\le t\le T}\Bigl(\|f-g\|_{H_x^s\mathcal H}
     +\|\partial_x(V-U-V_{\rm osc})\|_{H_x^s}\Bigr)
     \le C_{s,T}\delta M_s .
\end{equation}
The constants are uniform for $0<\varepsilon\le1$.
\end{theorem}

The two estimates have different uses. The first controls the
solution in terms of its initial energy for every $\varepsilon$.
The second gives convergence as soon as $\delta M_s$ tends to zero.

The spectral representation goes back to van Kampen~\cite{VanKampen}
and Case~\cite{Case}, who related the expansion in real phase
velocities to Landau's solution~\cite{Landau1946}.
Penrose~\cite{Penrose} characterized growing modes in terms of the
dispersion function. In 1994, Morrison~\cite{Morrison1994} used an
integral transform to express the quadratic energy of a perturbation
in terms of the continuous spectrum. In 2000, Morrison~\cite{Morrison2000}
proved boundedness and inversion results for the $G$-transform and
described its Hamiltonian interpretation in action-angle variables.
Heninger and Morrison~\cite{HeningerMorrison} later applied this
approach to kinetic equations with collisions. A related
diagonalization appears in Besse's work on the waterbag
continuum~\cite{Besse2}, in the work of Després \cite{Despres2014} on Landau damping, and in the study of the Vlasov--Euler system
by Bian, Grenier and Yang~\cite{BGY}.

\medskip

The main novelty of this paper is to use these left eigenforms to construct an energy which controls the Vlasov--Poisson system in a uniform way as $\eps$ goes to $0$.

\medskip

We use a transform $W_a$ that acts on the velocity variable of
each spatial Fourier coefficient $\widehat f_k$, where
$a=\varepsilon k^2$ and $k\ne0$. We choose its normalization so that
\[
 \|W_a\widehat f_k\|_{\mathcal H}^2
 =\|\widehat f_k\|_{\mathcal H}^2+\varepsilon|\widehat E_k|^2 .
\]
In Section~\ref{sec:frozen} we prove this identity and explain why
$W_0$ sends both $f_0'$ and $vf_0'$ to zero. The projection
\eqref{eq:short-constrained-data} subtracts a linear combination
of precisely these two functions from each nonzero mode.


\subsection*{The constrained system}


For the nonlinear problem we work in a frame in which the spatial
mean of the current is zero. Formally, setting $\varepsilon=0$ in
Poisson's equation gives $\rho_F=1$. The continuity equation then
gives $\partial_xj_F=0$, hence $j_F=0$. The momentum equation
$\partial_t j_F+\partial_x p_F=E^0\rho_F$ determines the limiting
field $E^0$. We obtain the system
\begin{equation}\label{eq:qn-common-limit}
 \partial_t F+v\partial_xF+E^0\partial_vF=0,\qquad
 \rho_F=1,\quad j_F=0,\quad E^0=\partial_xp_F .
\end{equation}
To see the difficulty in estimating $s$ spatial derivatives of $F$,
we differentiate the force term. The derivative of highest order
is $(\partial_x^{s+1}p_F)F_v$, which involves one more derivative
of $F$ than we wish to estimate. In Section~\ref{sec:limit-existence}
we apply the transform at $a=0$ with $F(t,x,\cdot)$ in place of
$f_0$. We show that this term cancels with a term from transport.
The two moments of $\partial_x^s F$ vanish for $s\ge1$, which
allows us to recover $\partial_x^s F$ from its transform.

\begin{theorem}[Local existence for the quasineutral system]\label{thm:limit-existence}
We assume that $s\ge6$ is an integer, $F_{\rm in}\ge0$ belongs to
$H^s_4$ and $\rho_{F_{\rm in}}=1$, $j_{F_{\rm in}}=0$ pointwise in $x$.
For each $x$ we assume that there exists a velocity $u_{\rm in}(x)$
such that $\partial_v F_{\rm in}(x,v)>0$ for $v<u_{\rm in}(x)$
and $\partial_v F_{\rm in}(x,v)<0$ for $v>u_{\rm in}(x)$. Thus
$u_{\rm in}(x)$ is the velocity at which $F_{\rm in}(x,\cdot)$
attains its maximum. Then there is a time $T_*>0$ for which
\eqref{eq:qn-common-limit} has a unique solution with initial value
$F_{\rm in}$ in the class
\[
 \begin{aligned}
 F&\in L^\infty(0,T_*;H^s_4)\cap C([0,T_*];H^{s-1}_3),\\
 E^0&\in L^\infty(0,T_*;H_x^{s-1})\cap C([0,T_*];H_x^{s-2}).
 \end{aligned}
\]
The solution is nonnegative. If $F_{\rm in}\in H^N_4$ for an integer
$N>s$, then $F\in L^\infty(0,T_*;H^N_4)$ on the same interval.

If, in addition, $-\partial_v^2 F_{\rm in}(x,u_{\rm in}(x))\ge\eta>0$
and, for some $R,K>0$,
\begin{equation}\label{eq:limit-tail-slope}
 |\partial_xF_{\rm in}(x,v)|\le K|\partial_v F_{\rm in}(x,v)|
                       \qquad (|v|\ge R),
\end{equation}
then, after a possible reduction of $T_*$, $F(t,x,\cdot)$ has a
unique maximum at $u_*(t,x)$, with the same strict signs on either
side and 
$$
-\partial_v^2F(t,x,u_*)\ge\eta/2.
$$
\end{theorem}

\subsection*{Ill-prepared initial data}\label{sec:ill-statement}

We now start with a family of initial distributions
$f_{\varepsilon,\rm in}\ge0$ for \eqref{eq:vp}. We assume
\[
 \iint f_{\varepsilon,\rm in}\,dv\,dx=2\pi,\qquad
 \iint v f_{\varepsilon,\rm in}\,dv\,dx=0 .
\]
The local density and current are
\[
 \rho_{\varepsilon,\rm in}=\int f_{\varepsilon,\rm in}\,dv,\qquad
 j_{\varepsilon,\rm in}=\int v f_{\varepsilon,\rm in}\,dv .
\]
For any function $h$ of zero spatial mean we denote by
$\partial_x^{-1}h$ the unique periodic primitive of $h$ with zero
mean. The initial density and current determine two functions
$A_\eps$ and $B_\eps$ by
\begin{equation}\label{eq:ipe-amplitudes}
 \begin{aligned}
 A_\eps
   &=\delta^{-1}\partial_x^{-1}(\rho_{\varepsilon,\rm in}-1)
     =\sqrt{\eps} E_\varepsilon(0),\\
 B_\eps
   &=j_{\varepsilon,\rm in}
     =-\varepsilon\partial_t E_\varepsilon(0).
 \end{aligned}
\end{equation}
Indeed, differentiating $\varepsilon\partial_x E_\varepsilon
=\rho_\varepsilon-1$ in time and using the continuity equation gives
$\partial_x(\varepsilon\partial_t E_\varepsilon+j_{f_\varepsilon})=0$.
At $t=0$ both terms have zero spatial mean, which gives the last
identity in \eqref{eq:ipe-amplitudes}. 

We will consider
\emph{ill-prepared} initial data by allowing $A_\eps$ and
$B_\eps$ to remain of order one. The initial field can then
be of order $\varepsilon^{-1/2}$ and its time derivative of order
$\varepsilon^{-1}$.

To obtain a distribution of unit density and zero current we
recenter the velocity and divide by the local density. We have
$$
\rho_{\varepsilon,\rm in}=1+\delta\partial_xA_\eps.
$$
The bound on $A_\eps$ in the next theorem ensures that
$\rho_{\varepsilon,\rm in}\ge1/2$ for small $\varepsilon$.
We define
\begin{equation}\label{eq:ipe-data}
 \begin{aligned}
 u_{\varepsilon,\rm in}(x)&=
     \frac{j_{\varepsilon,\rm in}(x)}{\rho_{\varepsilon,\rm in}(x)},\\
 F_{\varepsilon,\rm in}(x,v)&=
     \frac{f_{\varepsilon,\rm in}(x,v+u_{\varepsilon,\rm in}(x))}
          {\rho_{\varepsilon,\rm in}(x)} .
 \end{aligned}
\end{equation}
Here $u_{\varepsilon,\rm in}$ is the local mean velocity. With
$z=v+u_{\varepsilon,\rm in}(x)$ we obtain
\[
 \begin{aligned}
 \int F_{\varepsilon,\rm in}\,dv
  &=\frac{1}{\rho_{\varepsilon,\rm in}}
             \int f_{\varepsilon,\rm in}(x,z)\,dz=1,\\
 \int vF_{\varepsilon,\rm in}\,dv
  &=\frac{j_{\varepsilon,\rm in}
      -u_{\varepsilon,\rm in}\rho_{\varepsilon,\rm in}}
           {\rho_{\varepsilon,\rm in}}=0 .
 \end{aligned}
\]
We use the limit of $F_{\varepsilon,\rm in}$ as the initial datum
of \eqref{eq:qn-common-limit}.

\begin{theorem}[Quasineutral limit for ill-prepared data]\label{theononlinear}
We fix an integer $s\ge8$ and a real number $q>10$, and we put
$r=(q+2)/2$. For the family just described we assume that
\begin{equation}\label{eq:ipe-amp-bound}
 \|A_\eps\|_{H^{s-1}_x}
   +\|B_\eps\|_{H^{s-1}_x}\le C
\end{equation}
and that there exists $F_{\rm in}\in H^s_4$ such that
\begin{equation}\label{eq:ipe-in-bound}
 \|F_{\varepsilon,\rm in}-F_{\rm in}\|_{H^{s-2}_{r+2}}
                 \le C\delta .
\end{equation}
For each $x$ we assume that $F_{\rm in}(x,\cdot)$ has its maximum
at $u_{\rm in}(x)$, with $\partial_vF_{\rm in}>0$ to its left,
$\partial_vF_{\rm in}<0$ to its right and
\[
 -\partial_v^2F_{\rm in}(x,u_{\rm in}(x))\ge\eta>0 .
\]
We write $\partial_{x,v}^\gamma=\partial_x^i\partial_v^j$
and $|\gamma|=i+j$ for $\gamma=(i,j)$. We assume that there exist
$c_+,c_->0$ and $R_0>0$ such that
\begin{equation}\label{eq:ipe-tail}
 \big|\partial_{x,v}^{\gamma}
    (F_{\rm in}(x,v)-c_\pm|v|^{-q})\big|
 \le C_\gamma\langle v\rangle^{-q-2},
 \qquad \pm v\ge R_0,\quad |\gamma|\le s .
\end{equation}
We use $c_+$ for $v\ge R_0$ and $c_-$ for $v\le-R_0$.
The constants in these assumptions are independent of $\varepsilon$.

There exist $T>0$, $\varepsilon_0>0$ and $C_T>0$ such that the
following assertions hold for $0<\varepsilon\le\varepsilon_0$.

\smallskip
\noindent\textup{(i)} The system \eqref{eq:qn-common-limit} with
initial datum $F_{\rm in}$ has a unique solution
\[
 F\in L^\infty(0,T;H^s_4)\cap C([0,T];H^{s-1}_3).
\]

\smallskip
\noindent\textup{(ii)} The Vlasov--Poisson system \eqref{eq:vp}
with initial datum $f_{\varepsilon,\rm in}$ has a unique classical
solution $(f_\varepsilon,E_\varepsilon)$ on $[0,T]$.

\smallskip
\noindent\textup{(iii)} With $\theta=t/\delta$ we define
\begin{equation}\label{eq:ipe-phases}
 \begin{aligned}
 e_\varepsilon(t,x)&=A_\eps(x)\cos\theta
                          -B_\eps(x)\sin\theta,\\
 b_\varepsilon(t,x)&=A_\eps(x)\sin\theta
                          +B_\eps(x)\cos\theta .
 \end{aligned}
\end{equation}
Then
\begin{equation}\label{eq:ipe-result}
 \sup_{0\le t\le T}
 \|f_\varepsilon(t,x,v+b_\varepsilon(t,x))-F(t,x,v)\|_{L^2_r}
       \le C_T\sqrt{\varepsilon}
\end{equation}
and
\begin{equation}\label{eq:ipe-field-result}
 \sup_{0\le t\le T}\Big(
 \|\sqrt{\varepsilon}E_\varepsilon-e_\varepsilon\|_{L^2_x}
 +\|\varepsilon\partial_tE_\varepsilon+b_\varepsilon\|_{L^2_x}
 \Big)\le C_T\sqrt{\varepsilon}.
\end{equation}
\end{theorem}

Note the technical assumption \eqref{eq:ipe-tail} on the tails of the initial datum $F_{\rm in}$,
which simplifies the construction of the approximate solution at high velocities.
The function $e_\varepsilon$ approximates the scaled field
$\delta E_\varepsilon$. The function $b_\varepsilon$ gives the
translation in velocity. 

Let us now construct an explicit sequence $f_{\eps,\rm in }$. We choose any two fixed smooth functions $A_\eps,B_\eps$ of zero mean
on $\mathbb T$ and a distribution $F_{\rm in}$ satisfying the
assumptions above with unit density and zero current. We set
\[
 f_{\varepsilon,\rm in}(x,v)
  =(1+\delta A_\eps'(x))F_{\rm in}\!\left(x,v-
                 \frac{B_\eps(x)}{1+\delta A_\eps'(x)}\right).
\]
By integration in velocity we find
$\rho_{\varepsilon,\rm in}=1+\delta A_\eps'$ and
$j_{\varepsilon,\rm in}=B_\eps$. Hence we recover the prescribed amplitudes
$A_\eps$ and $B_\eps$, and $F_{\varepsilon,\rm in}=F_{\rm in}$.


\subsection*{Non-convergence in $H^{\sigma}$ with $\sigma > 1/2$}


We now show that the convergence in Theorem~\ref{theononlinear}
cannot in general be extended to $H^1_{x,v}$, even for smooth
initial data.

Let $q>10$, $0<\alpha<1/2$ and $r=(q+2)/2$. We take the explicit initial data
\begin{equation}\label{eq:standing-data}
 M_q(v)=c_q(1+v^2)^{-q/2},\qquad
 f_{\varepsilon,\rm in}(x,v)
       =(1+\alpha\delta\cos x)M_q(v),
\end{equation}
where $c_q$ is chosen such that $M_q$ has unit mass.
By \eqref{eq:ipe-amplitudes} and \eqref{eq:ipe-data},
\[
 A_\eps=\alpha\sin x,\qquad B_\eps=0,\qquad
 F_{\varepsilon,\rm in}=F_{\rm in}=M_q .
\]
The limiting solution is $F=M_q$, $E^0=0$. We write
\[
 b_\varepsilon(t,x)=\alpha\sin x\sin(t/\delta),\qquad
 g_\varepsilon(t,x,v)
 =f_\varepsilon(t,x,v+b_\varepsilon(t,x))-M_q(v).
\]

\begin{theorem}\label{thm:standing-wave}
There exists $T_*>0$, independent of $\varepsilon$, such that
\[
 \sup_{0\le t\le T_*}\|g_\varepsilon(t)\|_{L^2_r}\le C\delta .
\]
For every fixed $0<t\le T_*$ and every $\sigma>1/2$,
\[
 \lim_{\varepsilon\to0}\|f_\varepsilon(t)\|_{H^\sigma_{x,v}}
 =\lim_{\varepsilon\to0}\|g_\varepsilon(t)\|_{H^\sigma_{x,v}}
 =+\infty .
\]
\end{theorem}

The idea of the proof is to study the characteristics of
particles whose velocity is close to one of the two resonant
velocities $\pm\delta^{-1}$. In suitable variables, their
dynamics is a small perturbation of that of a pendulum.
Near the hyperbolic equilibrium of this pendulum, two
characteristics with different initial velocities may have
the same final velocity and exponentially close final positions.
This leads to large spatial derivatives of the distribution
function.


\subsubsection*{Notation}


Unless we specify otherwise, we integrate in $x$ over $\mathbb T$
and in $v$ over $\mathbb R$. Subscripts $t,x,v$ on a function
denote partial derivatives. We write $\|\cdot\|_2$ for the
unweighted $L^2$ norm in the variables of the function. The norm
in $L^2_r(dv)$ uses the measure $\langle v\rangle^{2r}\,dv$.
For a Hilbert space $X$, we write $H_x^m X$ for the space of
functions whose derivatives in $x$ of orders $0$ through $m$
belong to $L^2(\mathbb T;X)$. 
We write $C$ for a positive constant which may change from one
estimate to the next. A subscript indicates a dependence we wish
to emphasize.

We use the spatial Fourier coefficients
$\widehat h_k(v)=\langle h(x,v)e^{-ikx}\rangle_x$, $k\in\mathbb Z$.
For a function $q$ of velocity we use the Fourier transform
$$
\mathcal F_v q(\xi)=(2\pi)^{-1/2}\int e^{-iv\xi}q(v)\,dv.
$$
For $\Im z\ne0$ we define the Cauchy transform
\[
 Hq(z)=\int_{\mathbb R}\frac{q(v)}{v-z}\,dv .
\]
For real $c$ we define the two boundary values by
\[
 H_\pm q(c)=\lim_{\eta\downarrow0}Hq(c\pm i\eta).
\]
Plemelj's formula reads
\[
 H_\pm q(c)=H_{\rm pv}q(c)\pm i\pi q(c),\qquad
 H_{\rm pv}q(c)=\lim_{\eta\downarrow0}
           \int_{|v-c|>\eta}\frac{q(v)}{v-c}\,dv .
\]
With our Fourier
convention the multipliers of $H_+$ and $H_-$ are
$2\pi i\,\mathbf1_{\xi>0}$ and $-2\pi i\,\mathbf1_{\xi<0}$, respectively,
where $\mathbf1$ denotes an indicator function. Thus both operators
are bounded on $L^2$ and commute with differentiation.


\section{The linearized system}\label{sec:frozen}


We first study the evolution of one spatial Fourier coefficient.
Averaging \eqref{eq:linearized} in $x$ gives
$\partial_t\widehat f_0=0$, and $\widehat V_0=0$ by our choice
of the potential. For $k\ne0$, taking the $k$-th Fourier coefficient gives
\begin{equation}\label{eq:fourier}
\partial_t\widehat f_k+ikv\widehat f_k-ikf_0'\widehat V_k=0,
\qquad a\widehat V_k=\int_{\mathbb R}\widehat f_k\,dv.
\end{equation}
We eliminate $\widehat V_k$ using the second equation and obtain
\[
\partial_t\widehat f_k+ikB\widehat f_k=0,\qquad
(Bh)(v)=vh(v)-a^{-1}f_0'(v)\rho_h .
\]
In the first three subsections we construct a linear map $W_a$
such that 
$$
W_a(Bh)(c)=c(W_a h)(c).
$$
This construction is inspired by the work of Morrison \cite{Morrison1994,Morrison2000} and Besse \cite{Besse2}.


\subsection{The dispersion relation}\label{sec:dispersion}


\begin{lemma}[Dispersion relation]\label{lem:dispersion}
For a complex phase velocity $z$ with $\Im z\ne0$, a nonzero
solution proportional to $e^{ikx-ikzt}$ exists if and only if
\begin{equation}\label{eq:dispersion}
 D_a(z)=a-H(f_0')(z)
       =a-\int_{\mathbb R}\frac{f_0'(v)}{v-z}\,dv=0 .
\end{equation}
The function $D_a$ is holomorphic in each open half-plane. Its two
continuous traces on the real axis are
\begin{equation}\label{eq:traces}
 D_{a,\pm}(c)=D_{a,\rm pv}(c)\mp i\pi f_0'(c),\qquad
 D_{a,\rm pv}(c)=a-H_{\rm pv}(f_0')(c).
\end{equation}
\end{lemma}

\begin{proof}
We substitute $\widehat f_k(t,v)=h(v)e^{-ikzt}$ and
$\widehat V_k(t)=V_*e^{-ikzt}$ into \eqref{eq:fourier} and divide
the first equation by $ik e^{-ikzt}$. We obtain
\[
 (v-z)h(v)=f_0'(v)V_*,\qquad a V_*=\int h(v)\,dv.
\]
Since $v-z$ never vanishes on the real line, $V_*=0$ would imply
$h=0$. For $V_*\ne0$ we insert $h=f_0'V_* /(v-z)$ in the second
equation and divide by $V_*$. This gives \eqref{eq:dispersion}.
Conversely, at a zero of $D_a$ we can take $V_*=1$ and
$h=f_0'/(v-z)$. Differentiation under the integral gives holomorphy
and Plemelj's formula gives \eqref{eq:traces}.
\end{proof}

In the limiting case $a = 0$, we introduce 
$$
D_0=-H(f_0').
$$
To compute $D_a$ for large $|z|$
we write $v=(v-z)+z$. This gives
\[
 H(vq)(z)=\int q(v)\,dv+zHq(z).
\]
We apply this identity four times and obtain
\[
 H(f_0')(z)=-\sum_{j=0}^3\frac{1}{z^{j+1}}\int v^jf_0'(v)\,dv
                 +\frac{H(v^4f_0')(z)}{z^4}.
\]
Integration by parts gives $\int f_0'\,dv=0$ and
$\int v^j f_0'\,dv=-j\int v^{j-1}f_0\,dv$ for $1\le j\le3$.
In particular, the moments of orders one and two are $-1$ and
$-2\bar v$, respectively. Since $v^4 f_0'\in H^1(\mathbb R)$, its Cauchy
transform has bounded boundary values. The same bound holds in
each half-plane by the Poisson integral formula. We conclude that,
uniformly up to the real axis,
\begin{equation}\label{eq:dispersion-infinity}
 D_a(z)=a-z^{-2}-2\bar v z^{-3}+O(|z|^{-4}).
\end{equation}

\begin{lemma}\label{lem:single-peak}
We assume that $f_0$ satisfies \eqref{eq:single-peak}.
For every $a\ge0$ the function $D_a$ has no nonreal zero and
neither trace vanishes at any finite real point. For fixed $a>0$,
$\inf_{\Im z\ge0}|D_a(z)|>0$ with the upper trace on the boundary.
\end{lemma}

\begin{proof}
If $D_a(z)=0$ with $\Im z\ne0$, the imaginary and real parts
of \eqref{eq:dispersion} give
\[
 \int\frac{f_0'(v)}{|v-z|^2}\,dv=0,\qquad
 a=\int\frac{(v-\Re z)f_0'(v)}{|v-z|^2}\,dv.
\]
We add $\Re z-u$ times the first integral to the second. We obtain
\[
 a=\int\frac{(v-u)f_0'(v)}{|v-z|^2}\,dv<0
\]
by \eqref{eq:single-peak},
which is a contradiction. 

On the real line, the imaginary part
can vanish only at $u$, where 
$$
D_{a,\pm}(u)=a+\int_{\mathbb{R}} m(v) \,dv > 0,
$$
which also leads to a contradiction.

The lower bound for fixed $a>0$ follows from continuity and
\eqref{eq:dispersion-infinity}.
\end{proof}


\subsection{Left eigenforms}\label{sec:left-forms}


A left eigenform at $z$ is a linear functional $T$ for which
\begin{equation}\label{defileft}
 \langle T,Bh\rangle=z\langle T,h\rangle .
\end{equation}
We use the bilinear pairing of distributions with test functions.
Note that, for a solution of $\partial_t h+ikBh=0$, we have
\[
 \partial_t\langle T,h\rangle=-ik\langle T,Bh\rangle
       =-ikz\langle T,h\rangle .
\]

\begin{lemma}\label{lem:left-forms}
For $a>0$ and real $c$, the left eigenforms at $c$ are generated by
\begin{equation}\label{eq:left-form}
 \begin{aligned}
 L_c(h)&=D_{a,\rm pv}(c)h(c)+f_0'(c)H_{\rm pv}h(c)\\
       &=D_{a,+}(c)h(c)+f_0'(c)H_+h(c).
 \end{aligned}
\end{equation}
For $\Im z\ne0$ a nonzero left eigenform would require $D_a(z)=0$.
\end{lemma}

\begin{proof}
We insert $Bh=vh-a^{-1}f_0'\rho_h$ into \eqref{defileft} and set
$\eta=a^{-1}\langle T,f_0'\rangle$. Then
\[
 \langle T,(v-z)h\rangle=\eta\int h(v)\,dv ,
\]
so $(v-z)T=\eta$ in the sense of distributions. For nonreal $z$
we have $T=\eta/(v-z)$. The definition of $\eta$ then gives
$a\eta=\eta H(f_0')(z)$, or $\eta D_a(z)=0$.

For $z=c$ real, $T$ is of the form
\[
 T=\gamma\delta_c+\eta\,{\rm p.v.}(v-c)^{-1},\qquad
 a\eta=\gamma f_0'(c)+\eta H_{\rm pv}(f_0')(c),
\]
where $\gamma$ is a complex number.

\begingroup\emergencystretch=3em
Equivalently $D_{a,\rm pv}(c)\eta=f_0'(c)\gamma$.
By Lemma~\ref{lem:single-peak}, $D_{a,\rm pv}(c)$ and $f_0'(c)$
cannot both vanish. The solutions $(\gamma,\eta)$ are thus the
multiples of $(D_{a,\rm pv}(c),f_0'(c))$. This gives the first
formula in \eqref{eq:left-form}. To check the second, we expand
\[
 \begin{aligned}
 D_{a,+}h+f_0'H_+h
 &=D_{a,\rm pv}h-i\pi f_0'h+f_0'H_{\rm pv}h+i\pi f_0'h\\
 &=D_{a,\rm pv}h+f_0'H_{\rm pv}h ,
 \end{aligned}
\]
\endgroup
which ends the proof.
\end{proof}

We normalize these forms by setting
\begin{equation}\label{eq:W}
 (W_a h)(c)=\frac{L_c(h)}{D_{a,+}(c)}
       =h(c)+\frac{f_0'(c)}{D_{a,+}(c)}H_+h(c).
\end{equation}
The denominator is nonzero by Lemma~\ref{lem:single-peak}. The
last expression in \eqref{eq:W} also defines $W_0$ at every finite
$c$ for smooth data. 

For $a>0$ we apply $W_a$ to \eqref{eq:fourier}
after eliminating $\widehat V_k$. Since $W_aBh=cW_ah$, the function
$Z_k(t,c)=(W_a\widehat f_k(t))(c)$ satisfies
\begin{equation}\label{eq:Z}
 \partial_tZ_k+ikc Z_k=0,\qquad Z_k(t,c)=e^{-ikct}Z_k(0,c).
\end{equation}

\subsection{Inversion of the transform}\label{sec:inversion}

We denote by $\mathcal S$ the Schwartz space of smooth functions
whose derivatives of every order decay faster than any inverse
power of $|v|$.

\begin{proposition}\label{prop:inverse}
For each $a>0$, $W_a$ is a bounded bijection on $L^2(dv)$ with
bounded inverse
\begin{equation}\label{eq:inverse}
 W_a^{-1}Z=Z-f_0'H_+\!\left(\frac{Z}{D_{a,-}}\right).
\end{equation}
If $f_0\in\mathcal S$, both maps preserve $\mathcal S$.
In that case $W_0$ maps
$\{h\in\mathcal S:\rho_h=j_h=0\}$ bijectively onto $\mathcal S$,
with the same inverse formula at $a=0$, and
\[
 \ker_{\mathcal S} W_0=\operatorname{span}\{f_0',vf_0'\}.
\]
\end{proposition}

\begin{proof}
We start with a smooth compactly supported $h$ for $a>0$, or a
Schwartz function with both moments zero for $a=0$. For
$Z=W_a h$ we compute the difference between the upper and lower
boundary values of $Hh/D_a$. Since $H_+h-H_-h=2\pi i h$ and
$D_{a,-}-D_{a,+}=2\pi i f_0'$, we have
\[
 \begin{aligned}
 D_{a,-}H_+h-D_{a,+}H_-h
 &=D_{a,+}(H_+h-H_-h)+(D_{a,-}-D_{a,+})H_+h\\
 &=2\pi i\big(D_{a,+}h+f_0'H_+h\big)
 =2\pi i D_{a,+}Z.
 \end{aligned}
\]
Dividing by $D_{a,+}D_{a,-}$ gives the Riemann--Hilbert problem
\begin{equation}\label{RH}
 \frac{H_+h}{D_{a,+}}-\frac{H_-h}{D_{a,-}}
                 =2\pi i\,\frac{Z}{D_{a,-}} .
\end{equation}
We refer to this difference as the jump across the real axis.
By Lemma~\ref{lem:single-peak} the quotient $Hh/D_a$ is holomorphic
in both half-planes. We next check that it tends to zero at infinity.
The expansion
\[
 Hh(z)=-\frac{\rho_h}{z}-\frac{j_h}{z^2}+O(|z|^{-3})
\]
follows from the same identity as \eqref{eq:dispersion-infinity}.
For $a>0$ the denominator tends to $a$. For $a=0$ it is equivalent
to $-z^{-2}$, while $\rho_h=j_h=0$ gives $Hh=O(|z|^{-3})$.
Thus the quotient tends to zero in both cases. 

The solution of the Riemann--Hilbert problem is
\begin{equation}\label{eq:jump}
 \frac{Hh(z)}{D_a(z)}=H\!\left(\frac{Z}{D_{a,-}}\right)(z).
\end{equation}
In particular, the upper trace of \eqref{eq:jump} gives
\[
 Z=h+f_0'\frac{H_+h}{D_{a,+}}
   =h+f_0'H_+\!\left(\frac{Z}{D_{a,-}}\right),
\]
which proves \eqref{eq:inverse} for $Z=W_a h$.

Conversely, we start with $Z$ smooth and compactly supported for
$a>0$, or $Z\in\mathcal S$ for $a=0$, and define $h$ by
\eqref{eq:inverse}. The function $P=D_a H(Z/D_{a,-})$ satisfies
\[
 P_+-P_-=(D_{a,+}-D_{a,-})H_+(Z/D_{a,-})+2\pi i Z
        =2\pi i h .
\]
As above, $P=Hh$. At $a=0$, $D_0(z)=O(|z|^{-2})$ and
$H(Z/D_{0,-})(z)=O(|z|^{-1})$, so $Hh(z)=O(|z|^{-3})$.
Its expansion gives $\rho_h=j_h=0$. In both cases the upper
boundary value yields
\[
 W_a h=h+\frac{f_0'}{D_{a,+}}P_+
      =h+f_0'H_+\!\left(\frac{Z}{D_{a,-}}\right)=Z .
\]
For $a>0$ the bounds on $1/D_{a,\pm}$ and the $L^2$ boundedness of
$H_\pm$ extend both identities by density. For a Schwartz profile,
the derivatives of $1/D_{a,\pm}$ grow at most polynomially by
\eqref{eq:dispersion-infinity} and the trace is bounded. The factors
$f_0'$ in the two formulas then give the Schwartz assertions.

Finally,
\[
 W_a(f_0')=\frac{a f_0'}{D_{a,+}},\qquad
 W_a(vf_0')(c)=c W_a(f_0')(c).
\]
At $a=0$ both images vanish. We form the matrix whose columns
give the density and current of $f_0'$ and $vf_0'$, respectively,
\[
 \begin{pmatrix}0&-1\\-1&-2\bar v\end{pmatrix}.
\]
Its determinant is $-1$. Every Schwartz function can therefore be
written uniquely as the sum of a function with zero mass and current
and a linear combination of $f_0'$ and $vf_0'$. Injectivity on the
first space proves the kernel assertion.
\end{proof}

\begin{remark}
The norm of $W_a^{-1}$ on unweighted $L^2$ grows without bound
as $a$ tends to zero.
In fact $W_a(f_0')\to0$ pointwise as $a\downarrow0$, and
\eqref{eq:W} bounds its modulus by
$|f_0'|+\pi^{-1}|H_+f_0'|$ since $|D_{a,+}|\ge\pi|f_0'|$.
Dominated convergence gives $\|W_a(f_0')\|_2\to0$, whereas
$\|W_a^{-1}W_a(f_0')\|_2=\|f_0'\|_2>0$.
\end{remark}


\subsection{Uniform inversion in the kinetic energy space}
\label{sec:uniform-inversion}


We now measure $h=\widehat f_k$ in $\mathcal H$. Since
$\widehat E_k=-ik\widehat V_k$ and $a\widehat V_k=\rho_h$,
\[
 \varepsilon|\widehat E_k|^2
 =\varepsilon k^2\frac{|\rho_h|^2}{a^2}
 =\frac{|\rho_h|^2}{a}.
\]
The weight in $\mathcal H$ is $1/m=-(v-u)/f_0'$ and we use the
scalar product
$$
\langle h,g\rangle_{\mathcal H}=\int_{\mathbb{R}} \frac{h(v)\overline g(v)}{m} \,dv,
$$
linear in its first argument. The following identity
expresses the quadratic energy in spectral variables, as in
Morrison~\cite[Section~III]{Morrison1994}. For the symmetrization
of the Vlasov--Poisson equations we also refer to
Despr\'es~\cite{Despres2014}. We give a direct proof that yields
the two operator norms for every $a>0$.

\begin{proposition}\label{prop:uniform-inverse}
For $a>0$, $W_a$ maps $\mathcal H$ onto itself and
\begin{equation}\label{eq:spectral-energy}
 \|W_a h\|_{\mathcal H}^2
 =\|h\|_{\mathcal H}^2+\frac1a\left|\int_{\mathbb{R}} h\,dv\right|^2 
 = \|h\|_{\mathcal H}^2 +  \varepsilon|\widehat E_k|^2.
\end{equation}
In particular,
\begin{equation}\label{evanorm}
 \|W_a^{-1}\|_{\mathcal H\to\mathcal H}=1,\qquad
 \|W_a\|_{\mathcal H\to\mathcal H}=\left(1+a^{-1}\int_{\mathbb{R}} m\,dv\right)^{1/2}.
\end{equation}
\end{proposition}

\begin{proof}
For fixed $a>0$, both maps in Proposition~\ref{prop:inverse}
preserve $\mathcal H$. Indeed,
\[
 \|h\|_2\le\|\sqrt m\|_\infty\|h\|_{\mathcal H},\qquad
 \|f_0' h\|_{\mathcal H}\le\|(v-u)\sqrt m\|_\infty\|h\|_2 .
\]
We combine these inequalities with the $L^2$ bound for $H_+$
and the bounds on $1/D_{a,\pm}$ at fixed $a$.

To compute the norm of the inverse we first take
$Z\in C_c^\infty(\mathbb R\setminus\{u\})$ and introduce a real
parameter $\sigma$. We define
\[
 h_\sigma=W_a^{-1}(e^{-i\sigma c}Z),\quad
 \rho_\sigma=\int h_\sigma\,dv,\quad j_\sigma=\int vh_\sigma\,dv.
\]
By \eqref{eq:inverse} we have $vh_\sigma\in\mathcal H$, since
$v f_0'/\sqrt m$ is bounded. Differentiating
$W_a h_\sigma=e^{-i\sigma c}Z$ gives
$$
W_a(\partial_\sigma h_\sigma)=-icW_a h_\sigma=-iW_a(Bh_\sigma).
$$
Consequently
\[
 \partial_\sigma h_\sigma=-ivh_\sigma+\frac{i}{a}f_0'\rho_\sigma,
 \qquad \partial_\sigma\rho_\sigma=-ij_\sigma .
\]
The first term in the equation for $h_\sigma$ has a purely imaginary
scalar product with $h_\sigma$. Using $f_0'/m=-(v-u)$, we obtain
\[
 \begin{aligned}
 \frac12\frac{d}{d\sigma}\|h_\sigma\|_{\mathcal H}^2
  &=-\frac1a\Re\big(i\rho_\sigma
          (\overline{j_\sigma}-u\overline{\rho_\sigma})\big)
   =-\frac1a\Re(i\rho_\sigma\overline{j_\sigma}),\\
 \frac1{2a}\frac{d}{d\sigma}|\rho_\sigma|^2
  &=\frac1a\Re(-ij_\sigma\overline{\rho_\sigma})
   =\frac1a\Re(i\rho_\sigma\overline{j_\sigma}).
 \end{aligned}
\]
Adding these equalities shows that
$\|h_\sigma\|_{\mathcal H}^2+a^{-1}|\rho_\sigma|^2$ is independent
of $\sigma$.

We evaluate this constant as $\sigma\to+\infty$.
By \eqref{eq:inverse},
\[
 \|h_\sigma-e^{-i\sigma v}Z\|_{\mathcal H}
 \le \|f_0'/\sqrt m\|_\infty
         \|H_+(e^{-i\sigma\,\cdot}Z/D_{a,-})\|_2\longrightarrow0 .
\]
Indeed, for $q=Z/D_{a,-}$ the Fourier transform of
$e^{-i\sigma v}q(v)$ is $\mathcal F_v q(\xi+\sigma)$. By the
multiplier formula for $H_+$ and Plancherel's identity,
\[
 \|H_+(e^{-i\sigma\,\cdot}q)\|_2^2
 =4\pi^2\int_\sigma^\infty|\mathcal F_v q(\xi)|^2\,d\xi
 \longrightarrow0 .
\]
We next use Cauchy--Schwarz to estimate the density,
\[
 \left|\rho_\sigma-\int e^{-i\sigma v}Z(v)\,dv\right|
 \le\left(\int m\,dv\right)^{1/2}
                   \|h_\sigma-e^{-i\sigma v}Z\|_{\mathcal H}.
\]
The right-hand side tends to zero, and the integral on the left
tends to zero by the Riemann--Lebesgue lemma. Hence $\rho_\sigma\to0$.
Evaluating the constant at $\sigma=0$ and as $\sigma\to+\infty$
now gives
\[
 \|W_a^{-1}Z\|_{\mathcal H}^2
 +a^{-1}|\rho_{W_a^{-1}Z}|^2=\|Z\|_{\mathcal H}^2 .
\]
Functions supported away from $u$ are dense in $\mathcal H$ by
truncation, and the weight is continuous and positive on compact
subsets of $\mathbb R\setminus\{u\}$. We obtain
\eqref{eq:spectral-energy} by density, taking $Z=W_a h$.

The identity gives $\|W_a^{-1}Z\|_{\mathcal H}\le\|Z\|_{\mathcal H}$,
with equality for $Z=W_a h$ whenever $\rho_h=0$. This proves the
first equality in \eqref{evanorm}. For the second we use
\[
 |\rho_h|^2
 =\left|\int \frac{h}{\sqrt m}\sqrt m\,dv\right|^2
 \le\|h\|_{\mathcal H}^2\int m\,dv ,
\]
with equality for $h=m$.
\end{proof}

\subsection{The Sobolev energies}\label{sec:plasma-sobolev}

We define the energy $Q_{\varepsilon,s}$ by summing the squared
$\mathcal H$-norms of the transformed nonzero Fourier modes with their
Sobolev weights and adding the contribution of the zero mode,
\[
 Q_{\varepsilon,s}
 =2\pi\left(
   \|\widehat f_0\|_{\mathcal H}^2
   +\sum_{k\ne0}\left(\sum_{i=0}^s |k|^{2i}\right)
      \|W_{\varepsilon k^2}\widehat f_k\|_{\mathcal H}^2
 \right).
\]
By the spectral energy identity \eqref{eq:spectral-energy} and
Parseval's identity, we obtain
\[
 Q_{\varepsilon,s}
 =\|f\|_{H_x^s\mathcal H}^2+\varepsilon\|E\|_{H_x^s}^2.
\]
Spatial derivatives commute with \eqref{eq:linearized}. When we
differentiate the equation $\ell$ times in $v$, we obtain the term
$-E f_0^{(\ell+1)}$ on the right. The electric energy controls
$\sqrt\varepsilon E$, so an estimate of this term alone would
introduce a factor $\varepsilon^{-1/2}$. We instead use the moment
equations, obtained by integration against $1$ and $v$,
\[
 \partial_t\rho_f=-\partial_x j_f,\qquad
 \partial_tj_f=E-\partial_xp_f.
\]
Since the second equation contains $E$ with coefficient one, for
$i\ge0$, $\ell\ge1$ and $i+\ell\le s$ we define
\[
 F_{i,\ell}=\partial_x^i\partial_v^\ell f+
                      f_0^{(\ell+1)}\,\partial_x^i j_f .
\]
We use the two energies
\begin{equation}\label{eq:mixed-energy}
 \begin{aligned}
 Q_{\varepsilon,s}&=\|f\|_{H_x^s\mathcal H}^2
                           +\varepsilon\|E\|_{H_x^s}^2,\\
 \mathcal E_{\varepsilon,s}&=Q_{\varepsilon,s}
       +\sum_{\substack{i+\ell\le s\\\ell\ge1}}\|F_{i,\ell}\|_{L_w^2}^2 .
 \end{aligned}
\end{equation}
The first energy contains only derivatives in $x$. The sum in
the second energy accounts for all derivatives involving $v$.

\begin{proposition}\label{prop:mixed-energy}
For \eqref{eq:linearized} under \eqref{eq:single-peak}, $Q_{\varepsilon,s}$
is conserved. The energy $\mathcal E_{\varepsilon,s}$ is uniformly
equivalent to $Q_{\varepsilon,s}+\|f\|_{H_w^s}^2$ and satisfies
\begin{equation}\label{eq:gronwall}
 \left|\frac{d}{dt}\mathcal E_{\varepsilon,s}\right|
       \le C_s\mathcal E_{\varepsilon,s}
       \qquad(0<\varepsilon\le1),
\end{equation}
where $C_s$ depends only on $s$ and $f_0$.
\end{proposition}

\begin{proof}
For $0\le i\le s$ we
multiply the differentiated Vlasov equation by
$\partial_x^i f/m$ and integrate. We find
\[
 \begin{aligned}
 \frac12\frac{d}{dt}\|\partial_x^i f\|_{L_x^2\mathcal H}^2
 &=-\frac12\iint\frac{v}{m}\partial_x|\partial_x^i f|^2\,dv\,dx
 -\int\partial_x^i E\int\frac{f_0'}{m}\partial_x^i f\,dv\,dx\\
 &=\int\partial_x^i E\,\partial_x^i(j_f-u\rho_f)\,dx .
 \end{aligned}
\]
The first integral vanishes by periodicity and the second uses
$f_0'/m=-(v-u)$. From $\rho_f=\varepsilon\partial_x E$ we get
\[
 \partial_x(\varepsilon\partial_t E+j_f)
 =\partial_t\rho_f+\partial_xj_f=0 .
\]
Taking the spatial mean determines the integration constant, since
$\langle E\rangle_x=0$. Thus
$\varepsilon\partial_t E=-j_f+\langle j_f\rangle_x=-J_f$.
Since $\partial_x^i E$ also has zero
spatial mean, it follows that
\[
 \frac{\varepsilon}{2}\frac{d}{dt}\|\partial_x^i E\|_{L_x^2}^2
 =-\int_{\mathbb T}\partial_x^i E\,\partial_x^i j_f\,dx .
\]
Adding these identities cancels the current terms. The remaining
term vanishes because $\rho_f=\varepsilon\partial_x E$ and hence
\[
 \int_{\mathbb T}\partial_x^i E\,\partial_x^i\rho_f\,dx
 =\frac{\varepsilon}{2}\int_{\mathbb T}
        \partial_x\big|\partial_x^i E\big|^2\,dx=0 .
\]
Summing over $0\le i\le s$ gives
$Q_{\varepsilon,s}(t)=Q_{\varepsilon,s}(0)$.

To compare the two energies we first use
$\|h\|_{L^2_w}\le\|w\sqrt m\|_\infty\|h\|_{L_x^2\mathcal H}$.
For $j=1,2$ we have
\[
 \left\|\int v^j\partial_x^i f\,dv\right\|_{L^2_x}
 \le\left(\int v^{2j}m\,dv\right)^{1/2}\|\partial_x^i f\|_{L_x^2\mathcal H}.
\]
In particular,
$\|f_0^{(\ell+1)}\partial_x^i j_f\|_{L_w^2}
 \le C_s Q_{\varepsilon,s}^{1/2}$.
The triangle inequality applied in both directions to the definition
of $F_{i,\ell}$ proves the claimed equivalence.

We next compute the transport derivative of the two terms of
$F_{i,\ell}$. We obtain
\[
 \begin{aligned}
(\partial_t+v\partial_x)\partial_x^i\partial_v^\ell f
  &=-\ell\partial_x^{i+1}\partial_v^{\ell-1}f
-f_0^{(\ell+1)}\partial_x^i E,\\
 (\partial_t+v\partial_x)(f_0^{(\ell+1)}\partial_x^i j_f)
  &=f_0^{(\ell+1)}\big(\partial_x^i E-\partial_x^{i+1}p_f
+v\partial_x^{i+1}j_f\big).
 \end{aligned}
\]
Adding these two lines cancels the two terms containing the field. We are left with
\[
 \begin{aligned}
 (\partial_t+v\partial_x)F_{i,\ell}
    ={}&-\ell\,\partial_x^{i+1}\partial_v^{\ell-1}f
    +f_0^{(\ell+1)}
          \big(v\partial_x^{i+1}j_f-\partial_x^{i+1}p_f\big).
 \end{aligned}
\]
Here $(i+1)+(\ell-1)=i+\ell\le s$ and $i+1\le s$. The moment
bounds and the decay of $f_0^{(\ell+1)}$ thus bound the right-hand
side in $L^2_w$ by $C_s\mathcal E_{\varepsilon,s}^{1/2}$. Since
$w$ is independent of $x$,
\[
 \frac12\left|\frac{d}{dt}\|F_{i,\ell}\|_{L^2_w}^2\right|
 \le\|F_{i,\ell}\|_{L^2_w}
       \|(\partial_t+v\partial_x)F_{i,\ell}\|_{L^2_w}.
\]
We sum these inequalities and use conservation of $Q_{\varepsilon,s}$.
\end{proof}


\subsection{Proof of Theorem~\ref{thm:intro-linear}}\label{sec:linear-limit}


\paragraph{Bounds on $f$.}
We finish the proof of the first estimate in
Theorem~\ref{thm:intro-linear}. We first retain the Fourier modes
$|k|\le N$. For each $k\ne0$ we have
\[
\widehat f_k(t)=W_a^{-1}\big(e^{-ikct}W_a\widehat f_k(0)\big).
\]
For such a mode the formula
\[
\widehat f_k(t,v)=e^{-ikvt}\widehat f_k(0,v)
 +ik f_0'(v)\int_0^t e^{-ikv(t-\tau)}\widehat V_k(\tau)\,d\tau
\]
propagates the velocity derivatives in $L^2_w$.
The transport estimates above follow by integrating along
$x=x_0+vt$ and hold for finite initial energy. Gronwall's
inequality gives
$\mathcal E_{\varepsilon,s}(t)\le e^{C_st}\mathcal E_{\varepsilon,s}(0)$
with a constant independent of $N$ and $\varepsilon$.
Applying this estimate to the difference of two partial sums
shows that the solutions converge uniformly in time in the energy
norm. The equivalence of norms in Proposition~\ref{prop:mixed-energy}
now gives the first estimate.

\paragraph{Construction of $g$.}

Throughout the remainder of this subsection, we write
$\|h\|_r=\|h\|_{H_x^r\mathcal H}$.
We first construct the solution $g$ of \eqref{eqg}.
To compute $\rho_{g_{\rm in}}$ and $j_{g_{\rm in}}$, we use the identities
\[
 \int f_0'\,dv=0,\qquad\int vf_0'\,dv=-1,\qquad
 \int v^2 f_0'\,dv=-2\bar v .
\]
Inserting these identities in \eqref{eq:short-constrained-data} gives
\[
 \begin{aligned}
 \rho_{g_{\rm in}}&=\rho_{f_{\rm in}}-\rho_{f_{\rm in}}=0,\\
 j_{g_{\rm in}}&=j_{f_{\rm in}}+(-2\bar v+2\bar v)\rho_{f_{\rm in}}
                        -J_{f_{\rm in}}
                 =\langle j_{f_{\rm in}}\rangle_x .
 \end{aligned}
\]
Let us now construct $g$.
Since the spectral norm $\|W_0h\|_{\mathcal H}$ that controls the
evolution of each nonzero Fourier mode $h=\widehat g_k$ coincides
with $\|h\|_{\mathcal H}$ when $\rho_h=j_h=0$, we carry out the energy
calculation directly in $\mathcal H$.

On a nonzero mode $k$, the unknown $h=\widehat g_k$ satisfies
\[
 \partial_t h=-ikLh,\qquad Lh=vh+f_0'p_h,\qquad
 \rho_h(0)=j_h(0)=0.
\]
The map $h\mapsto f_0'p_h$ is bounded on $\mathcal H$. Indeed,
\[
 \|f_0'p_h\|_{\mathcal H}\le
 \|f_0'\|_{\mathcal H}\left(\int v^4m\,dv\right)^{1/2}
                             \|h\|_{\mathcal H}.
\]
For each fixed $k$ we can therefore solve
\[
 h(t,v)=e^{-ikvt}h(0,v)
      -ik f_0'(v)\int_0^t e^{-ikv(t-\tau)}p_{h(\tau)}\,d\tau
\]
by iteration in $C([0,T];\mathcal H)$. Indeed, the $n$-th iterate
of the integral operator has norm at most $(C|k|T)^n/n!$.

To sum over $k$ and construct $g$, we need a bound independent of $k$.
For this, we first take $h(0)$ in the domain of multiplication by $v$, that
is, $v h(0)\in\mathcal H$. The integral formula gives the same
property at every time since $vf_0'\in\mathcal H$. Taking the
first two moments of the equation gives
\[
 \partial_t\rho_h=-ikj_h,\qquad
 \partial_tj_h=-ik\left(p_h+p_h\int vf_0'\,dv\right)=0 .
\]
Thus both moments remain zero, and
\[
\begin{aligned}
\langle f_0'p_h,h\rangle_{\mathcal H}
=p_h\int_{\mathbb R}\frac{f_0'}{m}\,\overline h\,dv
=-p_h\int_{\mathbb R}(v-u)\overline h\,dv
=-p_h\,\overline{(j_h-u\rho_h)}=0.
\end{aligned}
\]
Since $\langle vh,h\rangle_{\mathcal H}$ is real, we obtain
\[
 \frac12\frac{d}{dt}\|h\|_{\mathcal H}^2
   =\Re\langle-ikLh,h\rangle_{\mathcal H}=0.
\]
The identity extends by density to all initial data in $\mathcal H$
with zero density and current, by truncating in velocity and applying
the projection \eqref{eq:short-constrained-data}.
The zero mode is constant. 

Parseval's identity now gives
\[
 \|g(t)\|_r^2
 =2\pi\sum_{k\in\mathbb Z}\left(\sum_{i=0}^r |k|^{2i}\right)
       \|\widehat g_k(0)\|_{\mathcal H}^2
 =\|g_{\rm in}\|_r^2 ,
\]
where the term with $i=0$ is $1$. In particular, the Fourier series
converges in $C([0,T];H_x^r\mathcal H)$, and uniqueness on each
mode gives uniqueness of $g$.

\paragraph{Study of $U$.}
We next estimate the potential $U$. We introduce the centered
moments $G_j=\int(v-\bar v)^j g\,dv$ for $0\le j\le5$.
The identity $G_2-p_g=-2\bar vj_g+\bar v^2\rho_g$ and the
constraints on $g$ show that $G_2-p_g$ is constant in $x$.
Consequently 
$$
U=-G_2+\langle G_2\rangle_x.
$$
We claim that
\begin{equation}\label{eq:short-moment-bound}
 \|D_t^\ell U(t)\|_{H_x^r}\le C_\ell\|g_{\rm in}\|_{r+\ell},
 \qquad 0\le\ell\le3 .
\end{equation}
Indeed, multiplying \eqref{eqg} by $(v-\bar v)^j$ and integrating
gives, for $0\le j\le4$,
\[
 D_tG_j=-\partial_xG_{j+1}
          +\partial_xU\int(v-\bar v)^j f_0'(v)\,dv .
\]
The integral vanishes for $j=2$. Thus $D_t U=\partial_x G_3$.
If 
$$
\mu_j=\int(v-\bar v)^jf_0(v)\,dv,
$$
integration by parts gives
\[
 \begin{aligned}
 D_t^2 U&=-\partial_{xx}G_4-3\mu_2\partial_{xx}U,\\
 D_t^3 U&=\partial_{xxx}G_5+4\mu_3\partial_{xxx}U
                                -3\mu_2\partial_{xx}D_tU .
 \end{aligned}
\]
The moments through order five are bounded on $\mathcal H$ since
$\int\langle v\rangle^{10}m\,dv<\infty$. These formulas and
$\|g(t)\|_r=\|g_{\rm in}\|_r$ give \eqref{eq:short-moment-bound}.

\paragraph{Construction of an approximate solution.}
With $V_{\rm osc}$ as in \eqref{eq:short-oscillating-potential}, we define
\[
 \begin{aligned}
 V_{\rm app}&=U+V_{\rm osc},\\
 g_{\rm app}&=g+\varepsilon f_0'
\Bigl[(v-\bar v)\partial_{xx}V_{\rm app}
 -\partial_xD_tV_{\rm app}\Bigr],
 \end{aligned}
\]
where $\partial_xD_t V_{\rm app}=\partial_{xt}V_{\rm app}
+\bar v\partial_{xx}V_{\rm app}$. Using the three integrals of
$f_0'$ at the beginning of the proof, we find
\[
 \begin{aligned}
 \rho_{g_{\rm app}}&=-\varepsilon\partial_{xx}V_{\rm app},\\
 j_{g_{\rm app}}-j_g
  &=\varepsilon\big(-\bar v\partial_{xx}V_{\rm app}
                  +\partial_xD_t V_{\rm app}\big)
    =\varepsilon\partial_{xt}V_{\rm app}.
 \end{aligned}
\]
The definition of $A$ and $B_1$ in
\eqref{eq:short-oscillating-potential} gives
$V_{\rm app}(0)=V(0)$ and $D_tV_{\rm app}(0)=D_t V(0)$.
In particular,
\[
 \begin{aligned}
 (g_{\rm app}-g)(0)
 &=\varepsilon f_0'\big((v-2\bar v)V_{xx}(0)-V_{xt}(0)\big)\\
 &=-f_0'\big((v-2\bar v)\rho_{f_{\rm in}}+J_{f_{\rm in}}\big)
 =f_{\rm in}-g_{\rm in}.
 \end{aligned}
\]
Thus the approximate solution has exactly the prescribed initial data.

\paragraph{Study of $g_{\rm app} - g$ and $f - g_{\rm app}$.}
We write $\partial_t+v\partial_x=D_t+(v-\bar v)\partial_x$.
Let $R$ be the error obtained by inserting $g_{\rm app}$ and $V_{\rm app}$ into the Vlasov equation, namely
$$
R:=(\partial_t+v\partial_x)g_{\rm app} -f_0'\partial_xV_{\rm app}.
$$
We now compute $R$.
First we have
\[
\begin{aligned}
(\partial_t+v\partial_x)(g_{\rm app}-g)
={}&\varepsilon f_0'\Bigl[
 (v-\bar v)D_t\partial_{xx}V_{\rm app}
 -\partial_xD_t^2V_{\rm app}\\
&
 +(v-\bar v)^2\partial_{xxx}V_{\rm app}
 -(v-\bar v)\partial_{xx}D_tV_{\rm app}\Bigr]\\
={}&\varepsilon f_0'\Bigl[
 (v-\bar v)^2\partial_{xxx}V_{\rm app}
 -\partial_xD_t^2V_{\rm app}\Bigr],
\end{aligned}
\]
since $D_t$ commutes with $\partial_x$. The equation for $g$ and
the identity $V_{\rm app}=U+V_{\rm osc}$ now give
\[
\begin{aligned}
R
=\varepsilon f_0'\Bigl[
(v-\bar v)^2\partial_{xxx}V_{\rm app}
 -\partial_xD_t^2U\Bigr].
\end{aligned}
\]
Indeed, the two terms $-\varepsilon f_0'\partial_xD_t^2V_{\rm osc}$
and $-f_0'\partial_xV_{\rm osc}$ cancel by
$\varepsilon D_t^2V_{\rm osc}=-V_{\rm osc}$.
The velocity integral of $R$ vanishes because
\[
 \int_{\mathbb R} f_0'\,dv=0,\qquad
 \int_{\mathbb R}(v-\bar v)^2f_0'\,dv
 =-2\int_{\mathbb R}(v-\bar v)f_0\,dv=0.
\]
By \eqref{eq:short-moment-bound} and the formula for $V_{\rm osc}$,
\[
 \|R(t)\|_s
 \le C_s\varepsilon\bigl(
      \|V_{\rm app}(t)\|_{H_x^{s+3}}
      +\|D_t^2U(t)\|_{H_x^{s+1}}\bigr)
 \le C_s\varepsilon M_s .
\]
We now estimate the difference between the solution $f$ and its approximation $g_{\rm app}$.
Subtracting the equations for $g_{\rm app}$ and $V_{\rm app}$
from those for $f$ and $V$, we obtain
\[
\begin{aligned}
 (\partial_t+v\partial_x)(f-g_{\rm app})
     -f_0'\partial_x(V-V_{\rm app})&=-R,\\
 -\varepsilon\partial_{xx}(V-V_{\rm app})
     &=\int_{\mathbb R}(f-g_{\rm app})\,dv .
\end{aligned}
\]
Both differences vanish at $t=0$. Since $\int_{\mathbb R}R\,dv=0$,
the continuity equation for $f-g_{\rm app}$ is unchanged. Let
$h=f-g_{\rm app}$ and let
$$
Y^2=\|h\|_s^2+\varepsilon\|\partial_x(V-V_{\rm app})\|_{H_x^s}^2.
$$
The calculation for $Q_{\varepsilon,s}$ leaves only the source term,
\[
 \frac12\frac{d}{dt}Y^2
 =-\Re\sum_{i=0}^s\int
       \langle\partial_x^i R,\partial_x^i h\rangle_{\mathcal H}\,dx
 \le \|R\|_s Y .
\]
Since $Y(0)=0$, integration gives
\[
 \left(\|f-g_{\rm app}\|_s^2+
       \varepsilon\|\partial_x(V-V_{\rm app})\|_{H_x^s}^2\right)^{1/2}
 \le \int_0^t\|R(r)\|_s\,dr
 \le C_{s,T}\varepsilon M_s.
\]
Finally, differentiating the formula for $V_{\rm osc}$ along
$x+\bar vt$ gives
\[
 (D_tV_{\rm osc})(t,x+\bar vt)
 =\varepsilon^{-1/2}\bigl(-A(x)\sin\theta+B_1(x)\cos\theta\bigr).
\]
Using the definition of $g_{\rm app}$, we obtain
\[
\begin{aligned}
\|g_{\rm app}-g\|_s
&\le C_s\varepsilon\bigl(
\|V_{\rm app}\|_{H_x^{s+2}}
+\|D_tU\|_{H_x^{s+1}}
+\|D_tV_{\rm osc}\|_{H_x^{s+1}}\bigr)
\le C_s\sqrt{\varepsilon}\,M_s.
\end{aligned}
\]
The triangle inequality for $f-g$ and the field estimate above,
with $V_{\rm app}=U+V_{\rm osc}$, give
\eqref{eq:short-filtered-limit}.

\begin{remark}
When $A=B_1=0$, the two estimates improve to
\begin{equation}\label{eq:short-prepared-limit}
\begin{aligned}
 \sup_{0\le t\le T}\|f-g\|_s
    &\le C_{s,T}\varepsilon M_s,\\
 \sup_{0\le t\le T}\|\partial_x(V-U)\|_{H_x^s}
    &\le C_{s,T}\varepsilon M_{s+2}.
 \end{aligned}
\end{equation}
We skip the proof of this claim.
\end{remark}


\section{Local existence for the constrained system}\label{sec:limit-existence}


We now prove Theorem~\ref{thm:limit-existence}. The field is
determined by the second moment $p_F$. For later use we record the
estimate
\[
 \left|\int v^j h(v)\,dv\right|
 \le \left(\int |v|^{2j}\langle v\rangle^{-2\ell}\,dv\right)^{1/2}
             \|h\|_{L^2_\ell(dv)},\qquad \ell>j+\tfrac12 .
\]
In particular, we can estimate $p_h$ with either $\ell=3$ or
$\ell=4$. The difficulty is the spatial derivative in
$E^0=\partial_x p_F$. 


\subsection{The dispersion function and the two constraints}


At fixed $x$, we use the profile $F(x,\cdot)$ of unit mass in the
dispersion function at $a=0$. 
As $D_{0,\pm}(z)$ behaves like $z^{-2}$ at infinity, we multiply it by $S(v)=1+v^2$ and define
\begin{equation}
d_\pm(c)=S(c)D_{0,\pm}(c).
\end{equation}
As $S(v)-S(z)=(v-z)(v+z)$ and $\int(v+z)F_v(v)\,dv=-1$, we have
\begin{equation} \label{eq:limit-symbol}
d_\pm(z) = S(z)D_{0,\pm}(z)=-1-H_\pm(SF_v)(z).
\end{equation}
Taking traces gives the last equality in \eqref{eq:limit-symbol}.
We write $D_0(F)$ and $d_\pm(F)$ when specifying the profile.

We now study $d_\pm$ and the related transforms $A_F$ and $T_F$.
The following Lemma is the equivalent for $D_0$ of Lemma \ref{lem:single-peak} which studied $D_a$
for $a > 0$.

\begin{lemma}[A uniform lower bound]\label{lem:limit-symbol}
For the datum of Theorem~\ref{thm:limit-existence}, $D_0(F_{\rm in})$
has no zero in either open half-plane and
\[
 \kappa_{\rm in}:=\inf_{x\in\mathbb T,\,c\in\mathbb R}
                  |d_+(F_{\rm in})(x,c)|>0 .
\]
If $F \in H^s_4$ is real, of unit mass, and if
\[
 \|d_+(F)-d_+(F_{\rm in})\|_\infty\le\kappa_{\rm in}/2,
\]
then $D_0(F)$ has no zero in either open half-plane and
$|d_\pm(F)|\ge\kappa_{\rm in}/2$.
\end{lemma}

\begin{proof}
At each $x$, the sign argument in Lemma~\ref{lem:single-peak}
applies at $a=0$ to $F_{\rm in}(x,\cdot)$ and gives nonvanishing
in both open half-planes and for both traces. For each of the two
profiles, $SF_v\in H^{s-1}$, so $H_\pm(SF_v)$ is continuous and
tends to zero uniformly in $x$ as $|c|\to\infty$. By the Poisson
formula, $H(SF_v)$ also tends to zero in the corresponding closed
half-planes. Thus $d_\pm(c)\to-1$ and $D_0(z)\sim-z^{-2}$.
Compactness in $(x,c)$ on bounded $c$-intervals gives
$\kappa_{\rm in}>0$.

The quotient $D_0(F)/D_0(F_{\rm in})-1$ is holomorphic in each
open half-plane and tends to zero at infinity. On the real axis
its two traces have modulus at most $1/2$ by the hypothesis and
complex conjugation. The maximum principle gives the same bound
in both half-planes. Hence $D_0(F)$ has no zero there and
$|d_\pm(F)|\ge |d_\pm(F_{\rm in})|/2\ge\kappa_{\rm in}/2$.
\end{proof}

We define the constraint space $X$ and the linear operator $L_F$ by
\[
 X=\Bigl\{ h:\rho_h=j_h=0\Bigr\},\qquad L_Fh=vh+F_vp_h .
\]
Since $\rho_{L_Fh}=j_h$ and $j_{L_Fh}=0$, $L_F$ preserves $X$.

We now introduce the transformation $T_F$ which is the restriction of $W_0$ to $X$
and study its properties.
We define
\begin{equation}\label{eq:limit-transform}
 A_F(c)=\frac{F_v(c)}{d_+(c)},\qquad
 T_Fh(c)=h(c)+A_F(c)H_+(Sh)(c).
\end{equation}

The next lemma is close to Proposition \ref{prop:inverse}
\begin{lemma}[The transform on the constraint space]\label{lem:limit-transform}
Assume the bounds of Lemma~\ref{lem:limit-symbol} and let $r=3$ or $4$.
Then $T_F$ is bounded on $L^2_r$ and maps $X\cap L^2_r$ bijectively
onto $L^2_r$, with inverse \eqref{eq:limit-inverse}. On $X\cap L^2_r$
we have $T_Fh=W_0h$, where $W_0$ is given by \eqref{eq:W} with
profile $F$. If also $vh\in L^2_r$, then 
$$
T_FL_Fh=cT_Fh.
$$
Moreover,
\begin{equation}\label{eq:limit-coercive}
 C^{-1}\|h\|_{L^2_r}\le\|T_Fh\|_{L^2_r}\le C\|h\|_{L^2_r}
 \qquad(h\in X\cap L^2_r).
\end{equation}
The constant is uniform in $x$ and depends only on the lower bound
on $|d_\pm|$ and on $\|\langle v\rangle^r F_v\|_\infty$.
\end{lemma}

\begin{proof}
The identity $H_+(Sh)=S H_+h+j_h+c\rho_h$ gives
$$
T_Fh=W_0h+A_F(j_h+c\rho_h).
$$
Also,
$H_+(vSh)=cH_+(Sh)+\rho_h+p_h$ whenever $vh\in L^2_r$.
Together with $H_+(SF_v)=-1-d_+$ this yields
\begin{equation}\label{eq:limit-cancellations}
 T_F(vh)=cT_Fh+A_F(\rho_h+p_h),\qquad T_F(F_v)=-A_F .
\end{equation}
Hence $T_FL_Fh=cT_Fh$ on $X$.

For $Z\in L^2_r$ define
\begin{equation}\label{eq:limit-inverse}
 h=Z-F_vH_+\!\left(\frac{SZ}{d_-}\right).
\end{equation}
The unweighted $L^2$ bound on $H_+$ gives
\[
 \begin{aligned}
 \|T_Fh-h\|_{L^2_r}
 &\le 2\pi\|\langle c\rangle^r A_F\|_\infty\|Sh\|_2,\\
 \|h-Z\|_{L^2_r}
 &\le 2\pi\|\langle v\rangle^r F_v\|_\infty
          \|1/d_-\|_\infty\|SZ\|_2
 \qquad\text{in \eqref{eq:limit-inverse}} .
 \end{aligned}
\]
Since $S\le\langle v\rangle^r$, both maps are bounded on $L^2_r$
with the stated dependence of the constants.

For $h\in C_c^\infty\cap X$ and $Z=T_Fh$, we use the jump argument
of Proposition~\ref{prop:inverse} at $a=0$. Lemma~\ref{lem:limit-symbol}
gives nonvanishing of $D_0$, and $Hh/D_0=O(|z|^{-1})$ at infinity
by the two constraints. The Cauchy argument $SZ/d_-$ is in $H^1_c$,
since $SF_v\in H^1_v$, $d_\pm+1\in H^1_c$ and $1/d_\pm$ are bounded.
Thus \eqref{eq:jump} gives $Hh/D_0=H(SZ/d_-)$, whose upper trace
gives \eqref{eq:limit-inverse}.

Conversely, for $Z\in C_c^\infty$ and $h$ given by
\eqref{eq:limit-inverse}, the converse jump argument in the same
proposition gives $Hh=D_0H(SZ/d_-)$. Since $SZ/d_-$ has compact
support, $Hh(iy)=O(|y|^{-3})$. The first two moments of $h$ are
finite by the weighted estimate, so the expansion on the imaginary
axis gives $\rho_h=j_h=0$. Taking the upper trace gives $T_Fh=Z$.

If $h_n\in C_c^\infty$ converges to $h\in X\cap L^2_r$, choose
an even $\xi\in C_c^\infty$ with $\int\xi\,dv=1$. Then
$h_n-\rho_{h_n}\xi+j_{h_n}\xi'$ belongs to $X$ and still converges
to $h$ in $L^2_r$. Density and the two bounds above give both
inverse identities and \eqref{eq:limit-coercive}. The boundedness
and inversion estimates extend to larger $r$ whenever
$\|\langle v\rangle^r F_v\|_\infty$ is finite.
\end{proof}


\subsection{An estimate for the regularized equation}


We construct the solution by adding diffusion in $x$ and $v$ and
then letting the diffusion coefficient $\nu$ tend to zero. 
We use
$\Delta=\partial_x^2+\partial_v^2$. For $0\le\nu\le1$ we consider
\begin{equation}\label{eq:limit-regularization}
 \mathcal D_v^\nu F=0,\qquad
 \mathcal D_v^\nu=\partial_t+v\partial_x+E^0\partial_v
-\nu(\partial_x^2+\partial_v^2),\qquad
 E^0=\partial_xp_F .
\end{equation}
The subscript $c$ in $\mathcal D_c^\nu$ means that $v$ is replaced by
$c$ throughout. For fixed $\nu>0$ we check that the two constraints
are preserved. We write $a=\rho_F-1$ and $j=j_F$ in this calculation.
Integrating \eqref{eq:limit-regularization} against $1$ and $v$
gives
\[
 (\partial_t-\nu\partial_{xx})a=-\partial_x j,\qquad
 (\partial_t-\nu\partial_{xx})j=E^0a .
\]
In the second equation the two terms $-\partial_xp_F+E^0\rho_F$
combine to give $E^0a$. We multiply the equations by $a$ and $j$,
respectively, and integrate in $x$. We find
\[
 \begin{aligned}
 \frac12\frac{d}{dt}(\|a\|_2^2+\|j\|_2^2)
  +\nu(\|a_x\|_2^2+\|j_x\|_2^2)
 &=\int(j a_x+E^0aj)\,dx\\
 &\le \frac\nu2\|a_x\|_2^2+C_\nu(\|a\|_2^2+\|j\|_2^2),
 \end{aligned}
\]
where $C_\nu$ depends on a bound for $E^0$.
As $a(0)=j(0)=0$, Gronwall's inequality gives $a=j=0$.
We now use these two identities to obtain an estimate independent
of $\nu$.

\begin{lemma}[Energy without loss of derivatives]\label{lem:limit-energy}
For $s\ge6$ and a smooth constrained solution of
\eqref{eq:limit-regularization}, we set $h=\partial_x^s F$, $Z=T_Fh$ and
\begin{equation}\label{eq:limit-energy}
 Y_s^2=\|Z\|_{L^2_4}^2+
  \sum_{\substack{i+j\le s\\(i,j)\ne(s,0)}}
              \|\partial_x^i\partial_v^j F\|_{L^2_4}^2 .
\end{equation}
On an interval on which $Y_s\le M$ and
$\|d_+(F)-d_+(F_{\rm in})\|_\infty\le\kappa_{\rm in}/2$, this
squared energy $Y_s^2$ is equivalent to $\|F\|_{H^s_4}^2$, and
\begin{equation}\label{eq:limit-energy-bound}
 \frac{d}{dt}Y_s^2\le C Y_s^2,\qquad
 \|\partial_t d_+\|_\infty\le C .
\end{equation}
Here $C=C(s,M,\kappa_{\rm in})$ is independent of $\nu$.
\end{lemma}

\begin{proof}
Note that the energy $Y_s$ uses $T_F h$ for the derivatives with the highest order in $x$, namely $\partial_x^{s}$.
The highest derivative in $v$, which leads to $E^0 \partial_v^{s+1} F$ in the equation,
is harmless since this term can be integrated by parts.

We first check that $Y_s$ controls the derivative
$h=\partial_x^s F$. All derivatives of order at most $s-1$
occur in the sum in \eqref{eq:limit-energy}. By Sobolev embedding
they control $\|\langle v\rangle^4F_v\|_\infty$.
Differentiating the two constraints gives
$\rho_h=\partial_x^s1=0$ and $j_h=\partial_x^s0=0$.
We can therefore use \eqref{eq:limit-coercive} to compare
$\|h\|_{L^2_4}$ and $\|Z\|_{L^2_4}$. This proves equivalence of
the two norms.

\smallskip
\noindent\emph{The equation for the highest spatial derivative.}
In $\partial_x^s(E^0F_v)$ we separate the terms in which all
derivatives fall on one factor. They are $E^0h_v$ and
$F_v\partial_x^sE^0=F_v\partial_xp_h$. Thus
\[
 \mathcal D_v^\nu h+F_v\,\partial_xp_h=R_s,\qquad
 R_s=-\sum_{\ell=1}^{s-1}\binom{s}{\ell}
                 (\partial_x^\ell E^0)\,\partial_x^{s-\ell} F_v .
\]
The moment bound gives $\|E^0\|_{H_x^{s-1}}\le C\|F\|_{H^s_4}$.
For $\ell\le s-2$ we estimate $\partial_x^\ell E^0$ in $L^\infty_x$.
For $\ell=s-1$ we use $L^2_x$ for the field and $L^\infty_x L^2_4(dv)$
for $F_{xv}$. This gives 
$$
\|R_s\|_{L^2_4}\le C Y_s.
$$
Note the term $F_v \partial_x p_h$ which involves $s+1$ derivatives. 
It turns out that it will be exactly cancelled in our estimates.

\smallskip
\noindent\emph{Transport and Cauchy transform.}
We now study the commutator
$\mathcal D_c^\nu H_+-H_+\mathcal D_v^\nu$
and prove that
\begin{equation}\label{eq:transport-cauchy}
 (\mathcal D_c^\nu H_+-H_+\mathcal D_v^\nu)q
 =-\partial_x\rho_q.
\end{equation}
This identity will be used to cancel the term
$F_v\partial_x p_h$ in the equation for $h$.

First, $H_+$ commutes with $\partial_t$ and $\partial_x$.
Moreover, for smooth and decaying functions $q$ and $\Im z>0$,
an integration by parts in velocity gives
\[
 \partial_z Hq(z)
 =\int_{\mathbb R}\frac{q(v)}{(v-z)^2}\,dv
 =H(\partial_v q)(z).
\]
Taking the upper boundary values, we obtain
\[
 \partial_c H_+q=H_+(\partial_v q),\qquad
 \partial_{cc} H_+q=H_+(\partial_{vv}q).
\]
Since $E^0$ is independent of velocity, it follows that
\[
 \begin{aligned}
 E^0\partial_c H_+q&=H_+(E^0\partial_v q),\\
 \nu(\partial_x^2+\partial_c^2)H_+q
 &=H_+\bigl(\nu(\partial_x^2+\partial_v^2)q\bigr).
 \end{aligned}
\]
The only nonzero contribution to the commutator
thus comes from the spatial transport term.
Writing $v=(v-z)+z$ in the Cauchy integral gives
\[
 H(vq)(z)=\rho_q+zHq(z).
\]
Taking the upper boundary value and differentiating in $x$,
we obtain
\[
 (c\partial_x H_+-H_+v\partial_x)q
 =-\partial_x\rho_q.
\]
Combining these identities yields (\ref{eq:transport-cauchy}).

In particular, for $q=Sh$, we have
$\rho_{Sh}=\rho_h+p_h=p_h$
since $\rho_h=0$. Therefore
\[
 \mathcal D_c^\nu H_+(Sh)
 =H_+(\mathcal D_v^\nu(Sh))-\partial_xp_h.
\]
When applying $\mathcal D_c^\nu$ to
$Z=h+A_FH_+(Sh)$, the commutator thus produces the term
$-A_F\partial_xp_h$.
On the other hand, by the equation for $h$ and
\eqref{eq:limit-cancellations}, we have
\[
 \begin{aligned}
 T_F(\mathcal D_v^\nu h)
 &=T_F R_s-T_F(F_v)\partial_xp_h
 =T_F R_s+A_F\partial_xp_h.
 \end{aligned}
\]
Combining these two contributions gives
\begin{equation} \label{BB}
 T_F(\mathcal D_v^\nu h)-A_F\partial_xp_h=T_F R_s.
\end{equation}
The two terms involving $s+1$ spatial derivatives of $F$
therefore cancel exactly.

\smallskip

\noindent\emph{Differentiation of the coefficients.}
We now compute $\mathcal D_c^\nu d_+$ and $\mathcal D_c^\nu A_F$.
For $q=S F_v$, integration by parts gives
$\rho_q=-\int2vF\,dv=-2j_F=0$. Differentiating the equation for
$F$ in velocity gives $\mathcal D_v^\nu F_v=-F_x$. Hence
\[
 \mathcal D_v^\nu(S F_v)=-S F_x+E^0 S'F_v
                          -\nu S''F_v-2\nu S'F_{vv}.
\]
We apply \eqref{eq:transport-cauchy} to $d_+=-1-H_+(S F_v)$
and then differentiate $d_+A_F=F_v$. The product rule for the
Laplacian gives
\begin{align*}
 \mathcal D_c^\nu d_+
   &=H_+(S F_x-E^0 S'F_v+\nu S''F_v+2\nu S'F_{vv}),\\
 d_+\mathcal D_c^\nu A_F
   &=-F_x-A_F\mathcal D_c^\nu d_++2\nu\nabla A_F\cdot\nabla d_+ .
\end{align*}
Here primes denote derivatives in velocity,
$\nabla=(\partial_x,\partial_c)$ on functions of $(x,c)$, and
$\nabla=(\partial_x,\partial_v)$ on functions of $(x,v)$.
For instance,
$\nabla A_F=(\nabla F_v-A_F\nabla d_+)/d_+$.

In the formula for $\mathcal D_c^\nu d_+$ every argument of
$H_+$ is bounded in $H^2$ by the $H^s_4$ bound for $F$ and
the $H^{s-1}_x$ bound for $E^0$. Since $H^2$ embeds in
$L^\infty$ in two variables and $|d_+|\ge\kappa_{\rm in}/2$,
we obtain
\[
 \|\langle c\rangle^4\mathcal D_c^\nu A_F\|_\infty+
 \|\langle c\rangle^4\nabla A_F\|_\infty+\|\nabla d_+\|_\infty\le C .
\]
For the time derivative we use $\partial_t d_+=-H_+(S F_{tv})$
with $F_{tv}=-v F_{xv}-E^0 F_{vv}-F_x+\nu\Delta F_v$.
The factor $vS$ is bounded by $\langle v\rangle^4$, so the $H^2$
norm of the argument is controlled by the stated Sobolev bounds.

\smallskip
\noindent\emph{The equation for $Z$.}
Recall that $Z=h+A_FH_+(Sh)$. By the product rule,
\[
 \mathcal D_v^\nu(Sh)
 =S\mathcal D_v^\nu h+E^0S'h-\nu S''h-2\nu S'h_v.
\]
Using \eqref{eq:transport-cauchy} and the fact that
$\rho_{Sh}=p_h$, we obtain
\[
 \begin{aligned}
 \mathcal D_c^\nu Z
 ={}&T_F(\mathcal D_v^\nu h)-A_F\partial_xp_h
       +(\mathcal D_c^\nu A_F)H_+(Sh)\\
    &+A_FH_+(E^0S'h-\nu S''h-2\nu S'h_v)\\
    &-2\nu\nabla A_F\cdot\nabla H_+(Sh).
 \end{aligned}
\]
Using (\ref{BB}) we obtain
\begin{align}
 \mathcal D_c^\nu Z
   ={}& T_F R_s+(\mathcal D_c^\nu A_F)H_+(Sh)
                         +E^0 A_F H_+(S'h) \notag\\
      &-\nu A_F H_+(S''h+2S'h_v)
                         -2\nu\nabla A_F\cdot\nabla H_+(Sh).
 \label{eq:limit-transformed}
\end{align}
\smallskip
\noindent\emph{Control of the first derivatives.}
We express the two derivatives of $h$ in terms of those of $Z$.
Differentiating \eqref{eq:limit-transform} gives
\[
 \begin{aligned}
 \partial_x Z&=T_F(h_x)+(\partial_x A_F)H_+(S h),\\
 \partial_c Z&=T_F(h_v)+(\partial_c A_F)H_+(S h)+A_FH_+(S'h).
 \end{aligned}
\]
Both $h_x$ and $h_v$ belong to $X$. For $h_v$ we use
$\rho_{h_v}=0$ and $j_{h_v}=-\rho_h=0$. We apply
\eqref{eq:limit-coercive} to these two identities to get
\[
 \|\nabla h\|_{L^2_4}\le C(\|\nabla Z\|_{L^2_4}+\|h\|_{L^2_4}).
\]

\noindent\emph{Closing the energy estimates.}
We write $P(c)=\langle c\rangle^8$ and denote the right-hand side
of \eqref{eq:limit-transformed} by $\mathcal R$. We multiply that
equation by $P\overline Z$, integrate and take the real part.
Integration by parts gives
\[
 \begin{aligned}
 \frac12\frac{d}{dt}\|Z\|_{L^2_4}^2+\nu\|\nabla Z\|_{L^2_4}^2
  ={}&\Re\iint P\mathcal R\overline Z\,dc\,dx\\
     &+\frac12\iint (E^0P'+\nu P'')|Z|^2\,dc\,dx .
 \end{aligned}
\]
The last integral is bounded by $C\|Z\|_{L^2_4}^2$ since
$|P'|+|P''|\le CP$. By the preceding estimates,
\[
 \left|\iint P\mathcal R\overline Z\,dc\,dx\right|
 \le C Y_s^2+C\nu Y_s\|\nabla Z\|_{L^2_4}
 \le C Y_s^2+\tfrac\nu2\|\nabla Z\|_{L^2_4}^2 .
\]
We move the last term to the left.

For each remaining derivative $h_{ij}=\partial_x^i\partial_v^j F$
in \eqref{eq:limit-energy} we have $i\le s-1$. Its equation is
\[
 \mathcal D_v^\nu h_{ij}
 =-j\,\partial_x^{i+1}\partial_v^{j-1}F
 -\sum_{\ell=1}^{i}\binom{i}{\ell}
     (\partial_x^\ell E^0)\partial_x^{i-\ell}\partial_v^{j+1}F ,
\]
where the first term is absent for $j=0$. The first term on
the right contains a derivative of order $i+j$. In the sum the total order on $F$
is at most $i+j$, and the field carries at most $s-1$ derivatives.
We use the same product estimates as for $R_s$ and obtain a bound
$CY_s$ in $L^2_4$. We repeat the preceding integration by parts
with $h_{ij}$ in place of $Z$. Summing the resulting inequalities
proves \eqref{eq:limit-energy-bound}.
\end{proof}

The existence of a solution for the limit system is then obtained by letting $\nu$ tend to zero
and using classical compactness arguments. We will not detail them further.

\subsection{Persistence of the velocity maximum}


\begin{lemma}[Persistence in the tails and at the maximum]\label{lem:limit-peak}
Under the additional assumptions of Theorem~\ref{thm:limit-existence},
the velocity profile keeps its strict monotonicity on each side of one
nondegenerate maximum for all sufficiently small times, uniformly in $x$.
\end{lemma}

\begin{proof}
We follow the characteristic starting at $(x_0,v_0)$, that is,
the solution of
\[
 \dot X=V,\qquad \dot V=E^0(t,X),\qquad
 (X(0),V(0))=(x_0,v_0).
\]
We differentiate the equation for $F$  in $x$ and in $v$. Along this curve we obtain
\[
 \frac{d}{dt}F_x=-E^0_xF_v,\qquad \frac{d}{dt}F_v=-F_x .
\]
Since $E^0_x$ is bounded, Gronwall's inequality bounds
$|F_x|+|F_v|$ along the curve by
$e^{Ct}(|\partial_xF_{\rm in}|+|\partial_vF_{\rm in}|)(x_0,v_0)$.
Integrating the second equation gives
\[
 |F_v(t,X,V)-\partial_vF_{\rm in}(x_0,v_0)|
 \le Ct\big(|\partial_xF_{\rm in}(x_0,v_0)|
              +|\partial_vF_{\rm in}(x_0,v_0)|\big).
\]
By \eqref{eq:limit-tail-slope} the right-hand side is at most
$Ct(1+K)|\partial_vF_{\rm in}(x_0,v_0)|$ when $|v_0|\ge R$.
We choose $t$ small enough that $Ct(1+K)\le1/2$.
Since $|V(t)-v_0|\le t\|E^0\|_\infty$, this preserves the required
signs at every sufficiently large positive and negative final velocity.

It remains to work on a compact velocity interval containing all
initial maxima. The implicit function theorem gives a continuous graph
$u_{\rm in}(x)$. In a uniform strip about it $F_{{\rm in},vv}\le-3\eta/4$.
On the compact complement of that strip the initial slope is bounded
away from zero. Continuity of $F$ in $C^2$ on compact sets preserves
both boundary signs and gives $F_{vv}\le-\eta/2$ throughout the strip
for short time. Thus each vertical line has exactly one zero of $F_v$
there, with the claimed curvature. Together with the tail estimate this
proves the remaining assertion of Theorem~\ref{thm:limit-existence}.
\end{proof}


\section{Quasineutral limit for ill-prepared initial data}\label{sec:ill-data}


The proof of Theorem~\ref{theononlinear} relies on the construction of an approximate
solution followed by an energy estimate. It turns out that the construction of the approximate
solution requires many different steps.


\subsection{Study of $F$}


We first study $F_{\rm in}$.
Since $r+2>5/2$, \eqref{eq:ipe-in-bound} allows us to pass to the
limit in both moments of \eqref{eq:ipe-data}. Hence
$F_{\rm in}\ge0$, $\rho_{F_{\rm in}}=1$ and $j_{F_{\rm in}}=0$.
Moreover, \eqref{eq:ipe-tail} gives
\[
 |\partial_x F_{\rm in}|=O(|v|^{-q-2}),\qquad
 |\partial_v F_{\rm in}|\sim q c_\pm |v|^{-q-1}
                       \quad(v\to\pm\infty).
\]
Thus \eqref{eq:limit-tail-slope} holds. By
Theorem~\ref{thm:limit-existence}, we obtain a solution $F$ of
\eqref{eq:qn-common-limit} on some interval $[0,T]$. We take $T$
small enough that $F_v$ keeps its signs on either side of the
maximum $u_*(t,x)$, that $F_{vv}(t,x,u_*)\le-\eta/2$, and that
$|d_\pm(F)|\ge\kappa_{\rm in}/2$. This proves assertion
\textup{(i)}. 

For $v\ne u_*(t,x)$, we define the weight
\[
 W(t,x,v)=-\frac{v-u_*(t,x)}{F_v(t,x,v)} .
\]
The next lemma gives bounds on the weight $W$ and the solution $F$.

\begin{lemma}\label{lem:weight-qn}
The function $W$ extends to a positive $C^1$ function across
$v=u_*(t,x)$. Uniformly on $[0,T]$,
\begin{equation}\label{eq:ipe-weight}
 \begin{aligned}
& C^{-1}\langle v\rangle^{2r}\le W\le C\langle v\rangle^{2r},\\
 &|\partial_t\log W|+
 \langle v\rangle\Bigl(|\partial_x\log W|+|\partial_v\log W|\Bigr)\le C .
 \end{aligned}
\end{equation}
We also have
\begin{equation}\label{eq:ipe-regularity}
 \begin{aligned}
 \|F\|_{H^7_{r+3}}+\|F_t\|_{H^6_{r+2}}+\|F_{tt}\|_{H^5_{r+1}}&\le C,\\
 \|E^0\|_{H^7_x}+\|E^0_t\|_{H^6_x}+\|E^0_{tt}\|_{H^4_x}&\le C .
 \end{aligned}
\end{equation}
\end{lemma}

\begin{proof}
Let $M_j=\int v^j F\,dv$. Integration of
\eqref{eq:qn-common-limit} against $v^j$ gives
\[
 \partial_t M_j=-\partial_x M_{j+1}+jE^0 M_{j-1}\qquad(j\ge1)
\]
whenever the moments involved are finite. Using $M_1=0$, we get
$\partial_tM_2=-\partial_x M_3$ and
$\partial_tM_3=-\partial_x M_4+3E^0 M_2$. Thus
\[
 E^0=\partial_x M_2,\qquad E^0_t=-\partial_{xx}M_3,\qquad
 E^0_{tt}=\partial_{xxx}M_4-3\partial_{xx}(E^0 M_2).
\]
The bound on $F$ in $H^8_4$ controls $M_2,M_3$ in $H^8_x$.
To justify the formula involving $M_4$ we need more decay.
By \eqref{eq:ipe-tail}, $F_{\rm in}\in H^7_{r+3}$ since
$2(r+3)-2q=8-q<-1$. We now regard $E^0$ as a given field.
For $i+j\le7$, the equation for $\partial_x^i\partial_v^j F$
is the one at the end of Lemma~\ref{lem:limit-energy} with
$\nu=0$. We multiply it by
$\langle v\rangle^{2(r+3)}\partial_x^i\partial_v^j F$
and sum. This gives
\[
 \frac{d}{dt}\|F\|_{H^7_{r+3}}^2
 \le C(1+\|E^0\|_{H^7_x})\|F\|_{H^7_{r+3}}^2 .
\]
Indeed, derivatives of $E^0$ through order six are bounded in
$L^\infty_x$. For the seventh derivative we use $L^2_x$ and put
$F_v$ in $L^\infty_x L^2_{r+3}(dv)$. The estimate first holds with
the bounded weights $\langle v\rangle^{r+3}/(1+\langle v\rangle^{r+3}/n)$,
whose logarithmic derivatives are bounded independently of $n$.
Passing to the limit gives the bound on $F$ in $H^7_{r+3}$.
Since $\int v^8\langle v\rangle^{-2(r+3)}\,dv<\infty$,
$M_4$ is bounded in $H^7_x$, and the formula for $E^0_{tt}$ gives
the bound in $H^4_x$. Finally,
\[
 F_t=-v F_x-E^0 F_v,\qquad
 F_{tt}=-v F_{xt}-E^0_t F_v-E^0 F_{vt}.
\]
Multiplication by $v$ maps $L^2_{\ell+1}$ into $L^2_\ell$.
These two equalities give the bounds on $F_t$ and $F_{tt}$ in
\eqref{eq:ipe-regularity}.

We next study $W$ for large velocities. We follow the characteristic
$(X(\tau),V(\tau))$ of $(v,E^0)$ ending at $(x,v)$ at time $t$.
We use $\dot V=\partial_x M_2(\tau,X)$ and $\dot X=V$ to obtain
\[
 \frac{d}{d\tau}\left(\frac{V(\tau)^2}{2}
                       -M_2(\tau,X(\tau))\right)
 =-\partial_t M_2(\tau,X(\tau)).
\]
After integration this reads
\[
 \frac{V(0)^2-v^2}{2}
 =M_2(0,X(0))-M_2(t,x)+\int_0^t\partial_t M_2(\tau,X(\tau))\,d\tau .
\]
The derivatives of the flow in $(x,v)$ through order two are
bounded by the differentiated characteristic equations, since
$E^0$ and its first two derivatives are bounded. The right-hand
side and its derivatives through order two are bounded as well,
by $\partial_tM_2=-\partial_xM_3$. Since $V(0)=v+O(1)$, the
denominator in
\[
 V(0)-v=\frac{V(0)^2-v^2}{V(0)+v}
\]
has modulus at least $|v|$ for large $|v|$. This proves
$V(0)-v=O(|v|^{-1})$ with the same bound on its first two
derivatives. For $P_\pm(v)=c_\pm|v|^{-q}$ we write
\[
 P_\pm(V(0))-P_\pm(v)
 =(V(0)-v)\int_0^1P_\pm'(v+\lambda(V(0)-v))\,d\lambda .
\]
This difference and its derivatives through order two are
$O(|v|^{-q-2})$. Since $F(t,x,v)=F_{\rm in}(X(0),V(0))$,
the chain rule and \eqref{eq:ipe-tail} give
\[
 F_v=(c_\pm|v|^{-q})'+O(|v|^{-q-2}),\qquad
 |F_x|+|F_{xv}|+|F_{vv}|=O(|v|^{-q-2}).
\]
It follows that $W$ is comparable to $|v|^{q+2}=|v|^{2r}$ for
large $|v|$. We compute
\[
 \begin{aligned}
 \partial_v\log W&=\frac{1}{v-u_*}-\frac{F_{vv}}{F_v},\\
 \partial_x\log W&=-\frac{\partial_xu_*}{v-u_*}-\frac{F_{xv}}{F_v},\\
 \partial_t\log W&=-\frac{\partial_tu_*}{v-u_*}-\frac{F_{tv}}{F_v}.
 \end{aligned}
\]
The first two expressions are $O(|v|^{-1})$.
In the third we use $F_{tv}=-vF_{xv}-F_x-E^0F_{vv}=O(|v|^{-q-1})$.
The derivatives of $u_*$ are bounded since differentiating
$F_v(t,x,u_*)=0$ gives
$\partial_\alpha u_*=-F_{v\alpha}/F_{vv}$ at $v=u_*$ for
$\alpha=t,x$. This proves \eqref{eq:ipe-weight} at large velocities.
Near the maximum we write
\[
 \frac{F_v(t,x,v)}{v-u_*}
   =\int_0^1 F_{vv}(t,x,u_*+\lambda(v-u_*))\,d\lambda .
\]
Since $F_{vv}(t,x,u_*)\le-\eta/2$, this formula extends $W$
across the maximum as a positive $C^1$ function. Its value there is
$-1/F_{vv}(t,x,u_*)$. On the remaining compact set $|F_v|$ is bounded
away from zero.
\end{proof}


\subsection{Study of \texorpdfstring{$f_\eps$}{f\_ε} and notations}


By \eqref{eq:ipe-amp-bound}, \eqref{eq:ipe-data},
\eqref{eq:ipe-tail} and \eqref{eq:ipe-in-bound}, the initial datum
$f_{\varepsilon,\rm in}$ and its first derivatives are bounded by
$C\langle v\rangle^{-r-2}$. For fixed $\varepsilon>0$, the classical
theory for the one-dimensional periodic Vlasov--Poisson system
gives a unique classical solution on $[0,T]$. This proves \textup{(ii)}.

The first two moment equations and Poisson's equation give
\begin{equation}\label{eq:ipe-mom}
 \begin{aligned}
 \partial_t\rho_\varepsilon+\partial_x j_{f_\varepsilon}&=0,\\
 \partial_t j_{f_\varepsilon}
   &=E_\varepsilon-\partial_x
        \big(p_{f_\varepsilon}-\varepsilon E_\varepsilon^2/2\big),\\
 \varepsilon\partial_t E_\varepsilon&=-j_{f_\varepsilon}.
 \end{aligned}
\end{equation}
Indeed, the force in the momentum equation is
\[
 E_\varepsilon\rho_\varepsilon
 =E_\varepsilon(1+\varepsilon\partial_x E_\varepsilon)
 =E_\varepsilon+\varepsilon\partial_x(E_\varepsilon^2/2).
\]
Its spatial mean vanishes, so
$\langle j_{f_\varepsilon}\rangle_x$ remains zero. The argument
after \eqref{eq:ipe-amplitudes} therefore applies at every time
and gives the third equation of \eqref{eq:ipe-mom}. We
differentiate this equation in time and substitute the second
one, which gives
\begin{equation}\label{eq:ipe-oscillator}
(1+\eps \partial_{tt})E_\varepsilon
=\partial_x \Bigl(p_{f_\varepsilon}- \frac{\eps}{2} E_\varepsilon^2 \Bigr).
\end{equation}
In the sequel, we use $\theta$ as a separate variable of period
$2\pi$. Each coefficient in our approximation is a function of
$t$ and $\theta$ which we evaluate at $\theta=t/\delta$ only
after differentiating. In the rest of this section the letter $w$ denotes the translated
velocity. We set
\[
 e=A_\eps \cos\theta-B_\eps \sin\theta,\qquad b=A_\eps \sin\theta+B_\eps \cos\theta,
 \qquad w=v-b .
\]
Primes on $A_\eps$ and $B_\eps$ denote spatial derivatives. We have
$$
b_\theta=e,  
\qquad
e_\theta=-b
$$ 
and, at phase zero, $w=v-B_\eps$.
At $\theta=t/\delta$ we recover $e_\varepsilon$ and
$b_\varepsilon$ from \eqref{eq:ipe-phases}.


\subsection{From \texorpdfstring{$F_{\rm in}$ to $F_{\eps,\rm in}$}{F\_in to F\_(ε,in)}}
\label{sec:ill-slow}


In this section, we take into account the fact that $F_{\eps, \rm in}$ may be different from $F_{\rm in}$
and may only converge to it.
We introduce  the rescaled difference
\begin{equation}\label{eq:ipe-hin}
 H_{\rm in}(x,w)
  =\frac{f_{\varepsilon,\rm in}(x,w+B_\eps(x))-F_{\rm in}(x,w)}{\delta}
\end{equation}
and the transport operator
$$
\mathcal L=\partial_t+w\partial_x+E^0\partial_w.
$$

\begin{lemma}\label{lem:ipe-slow}
We define $G_{\rm in}$ by
\begin{equation}\label{eq:ipe-gin}
 G_{\rm in}=H_{\rm in}-A_\eps\partial_xF_{\rm in}
    -(B_\eps A_\eps'-wA_\eps')\partial_wF_{\rm in}.
\end{equation}
Then 
$$
G_{\rm in}\in X.
$$
The linear equation
\begin{equation}\label{eq:ipe-slow}
 \mathcal L G+F_w\partial_xp_G=0,\qquad
 p_G=\int w^2G\,dw,\qquad G(0)=G_{\rm in}
\end{equation}
has a unique solution with values in $X$ satisfying
\begin{equation}\label{eq:ipe-slow-bound}
\sup_{0\le t\le T}
\Bigl(\|G\|_{H^4_{r+2}}+\|G_t\|_{H^3_{r+1}}
+\|G_{tt}\|_{H^2_r}\Bigr)\le C_T .
\end{equation}
\end{lemma}

\begin{proof}
Let
$$
a_\varepsilon(x)= \frac{B_\eps A_\eps'}{1+\delta A_\eps'}.
$$
\paragraph{Construction of $G_{\rm in}$.}
To study $H_{\rm in}$, we use $B_\eps-u_{\varepsilon,\rm in} =\delta a_\varepsilon$ and invert \eqref{eq:ipe-data}.
We obtain
\[
 f_{\varepsilon,\rm in}(x,w+B_\eps)=
 (1+\delta A_\eps')F_{\varepsilon,\rm in}
 \left(x,w+\delta\frac{B_\eps A_\eps'}{1+\delta A_\eps'}\right).
\]
This leads to
\[
 \begin{aligned}
 H_{\rm in}(x,w)
  ={}&(1+\delta A_\eps')\,
       \frac{(F_{\varepsilon,\rm in}-F_{\rm in})(x,w+\delta a_\varepsilon)}{\delta}\\
     &+A_\eps'F_{\rm in}(x,w+\delta a_\varepsilon)
        +a_\varepsilon\int_0^1\partial_wF_{\rm in}(x,w+\lambda\delta a_\varepsilon)\,d\lambda .
 \end{aligned}
\]
The function $a_\varepsilon$ is bounded in $H_x^6$ by \eqref{eq:ipe-amp-bound}.
The first line is bounded in $H^4_{r+2}$ by \eqref{eq:ipe-in-bound}
and the translation estimate used for $f_{\varepsilon,\rm in}$.
For the second line we use \eqref{eq:ipe-regularity}. This proves
$$
\|H_{\rm in}\|_{H^4_{r+2}}\le C.
$$
Taking moments in $w$ in \eqref{eq:ipe-hin} gives
\[
 \int_{\mathbb{R}} H_{\rm in}(w)\,dw=A_\eps',
 \qquad
 \int_{\mathbb{R}} wH_{\rm in}(w)\,dw=\delta^{-1}\Bigl(B_\eps-B_\eps(1+\delta A_\eps')\Bigr)=-B_\eps A_\eps'.
\]
We now correct $H_{\rm in}$ by a combination of $\partial_x F_{\rm in}$ and $\partial_w F_{\rm in}$
to obtain an initial datum $G_{\rm in } \in X$.
For this, we observe that the density and current of $A_\eps\partial_xF_{\rm in}$ vanish since
$\rho_{F_{\rm in}}=1$ and $j_{F_{\rm in}}=0$. Moreover, integration
by parts gives
\[
 \begin{aligned}
 \int(B_\eps A_\eps'-wA_\eps')\partial_wF_{\rm in}\,dw
  &=A_\eps'\int F_{\rm in}\,dw=A_\eps',\\
 \int w(B_\eps A_\eps'-wA_\eps')\partial_wF_{\rm in}\,dw
  &=-\int(B_\eps A_\eps'-2wA_\eps')F_{\rm in}\,dw=-B_\eps A_\eps'.
 \end{aligned}
\]
This implies that $G_{\rm in}$, defined in the lemma, satisfies
$G_{\rm in}\in X$.
The estimate
$\|w\partial_wF_{\rm in}\|_{H^4_{r+2}}\le C\|F_{\rm in}\|_{H^5_{r+3}}$
and \eqref{eq:ipe-regularity} imply $\|G_{\rm in}\|_{H^4_{r+2}}\le C$.
Note that the function $G_{\rm in}$ may depend on $\varepsilon$ and need
not converge.

\paragraph{The equation for $G$.}
We next describe how $G$ evolves.
Let 
$$
p_G=\int w^2G\,dw.
$$
On the left-hand side of
\eqref{eq:qn-common-limit} we replace $F$ by $F+\delta G$ and
$E^0$ by $E^0+\delta\partial_xp_G$.
Since $\mathcal L F=0$, collecting the terms of order $\delta$ gives
\[
\mathcal L G+F_w\partial_xp_G
 = 0.
\]
Lemma~\ref{lem:ipe-average} will show that the
oscillations in the full system lead to the same equation.

We use Lemma~\ref{lem:limit-transform} with the function
$F(t,x,\cdot)$ and denote by $U_F$ the inverse of the restriction of $T_F$ to $X$. In velocity
variables $w$ and $c$ the two maps read
\[
 T_F G=G+A_F H_+(SG),\qquad
 U_F Z=Z-F_wH_+\!\left(\frac{S Z}{d_-}\right).
\]
We first prove the following lemma.
\begin{lemma}
We have
\[
\|T_FG\|_{H^4_{r+2}}\le C_T\|G\|_{H^4_{r+2}},
\qquad
\|U_FZ\|_{H^4_{r+2}}\le C_T\|Z\|_{H^4_{r+2}}.
\]
\end{lemma}

\begin{proof}
The weighted bound on $F_w$ in \eqref{eq:ipe-regularity} allows us
to use Lemma~\ref{lem:limit-transform} with exponents $r+1$ and $r+2$. In particular,
$U_F Z\in X$ for every $Z\in L^2_{r+2}$, and $T_FU_FZ=Z$.

We need the same bounds for derivatives in both variables up to
order four. We write $F_c(t,x,c)=\partial_w F(t,x,c)$ and
$\mathcal L_c=\partial_t+c\partial_x+E^0\partial_c$.
By \eqref{eq:ipe-regularity} and the lower bound on $|d_\pm|$,
the functions
\[
 1/d_\pm,\qquad \langle c\rangle^{r+2} F_c,\qquad
 \langle c\rangle^{r+2} A_F,\qquad
 \langle c\rangle^{r+2}\mathcal L_c A_F
\]
and all their derivatives in $(x,c)$ of order at most four are
bounded. For the last coefficient we use the identity
\[
 d_+\mathcal L_c A_F=-F_x-A_F H_+(S F_x-E^0S'F_c)
\]
from Lemma~\ref{lem:limit-energy}. The arguments of $H_+$ here
and in the definition of $d_+$ belong to $H^6$. All their
derivatives through order four are therefore bounded after applying
$H_+$, by Sobolev embedding in two variables. For example, the
product rule gives
\[
 \|A_F H_+(S G)\|_{H^4_{r+2}}
 \le C\|\langle c\rangle^{r+2}A_F\|_{W^{4,\infty}}
          \|S G\|_{H^4}
 \le C_T\|G\|_{H^4_{r+2}},
\]
where $W^{4,\infty}$ denotes the space of bounded functions with
bounded derivatives through order four. The same argument applied
to $F_wH_+(S Z/d_-)$ bounds $U_F$ on $H^4_{r+2}$.
\end{proof}


\paragraph{Equation for $Z$.}
We now write a closed equation for $Z$.
We apply \eqref{eq:transport-cauchy} with $\nu=0$ and
$q=S G$. For $G\in X$ we have $\rho_{SG}=p_G$, so
\[
 \mathcal L_c H_+(S G)
 =H_+(S\mathcal L G)+E^0 H_+(S'G)-\partial_xp_G .
\]
Multiplying by $A_F$ and using $T_F(F_w)=-A_F$ gives
\begin{equation}\label{eq:ipe-slow-transform}
 \begin{aligned}
 \mathcal L_c(T_FG)
 ={}&T_F(\mathcal L G+F_w\partial_xp_G)
 +(\mathcal L_c A_F)H_+(SG)+E^0 A_F H_+(S'G).
 \end{aligned}
\end{equation}
If $G$ satisfies \eqref{eq:ipe-slow}, the first term on the right-hand side
vanishes. We can therefore construct $Z=T_FG$ first. We solve
\[
 \mathcal L_c Z=(\mathcal L_c A_F)H_+(S U_F Z)
                     +E^0 A_F H_+(S'U_F Z),\qquad
 Z(0)=T_{F_{\rm in}}G_{\rm in}.
\]
We denote the right-hand side of the evolution equation by
$\mathcal B(t)Z$. By the preceding estimates,
$$
\|\mathcal B(t)Z\|_{H^4_{r+2}}\le C_T\|Z\|_{H^4_{r+2}}.
$$
We denote by $\mathcal U(t,\tau)$ the operator which transports a
function from time $\tau$ to time $t$ along $\dot x=c$,
$\dot c=E^0(t,x)$. The weighted estimate of
Lemma~\ref{lem:weight-qn} with four derivatives bounds
$\mathcal U(t,\tau)$ on $H^4_{r+2}$. We can thus iterate
\[
 Z(t)=\mathcal U(t,0)Z(0)
       +\int_0^t\mathcal U(t,\tau)\mathcal B(\tau)Z(\tau)\,d\tau .
\]
The norm of the $n$-fold integral is at most
$(C_T t)^n/n!$ times a bound on the initial term. This gives a
unique solution on $[0,T]$ satisfying
\[
 \sup_{0\le t\le T}\|Z(t)\|_{H^4_{r+2}}
                       \le C_T\|G_{\rm in}\|_{H^4_{r+2}} .
\]
\paragraph{Study of $G$.}
We set $G=U_F Z$. Then $G\in X$ and $T_FG=Z$. The equation for $Z$
gives $Z_t\in L^\infty H^3_{r+1}$. Differentiating $U_F$ in time
introduces $F_{wt}$ and $\partial_t d_-=-H_-(S F_{wt})$.
By \eqref{eq:ipe-regularity}, $\langle w\rangle^{r+2}F_{wt}$ and
$\partial_t d_-$ are bounded in $H^5$. Hence
$G_t\in L^\infty H^3_{r+1}$. To recover the equation for $G$, we
put 
$$
Q=\mathcal L G+F_w\partial_xp_G.
$$
Since $G\in X$, we get
\[
 \begin{aligned}
 \rho_Q&=\partial_t\rho_G+\partial_x j_G=0,\\
 j_Q&=\partial_tj_G+\partial_xp_G-E^0\rho_G-\partial_xp_G=0 .
 \end{aligned}
\]
Thus $Q\in X$. The equation for $Z$ and
\eqref{eq:ipe-slow-transform} give $T_F Q=0$. Injectivity on $X$
proves $Q=0$. Moreover,
$G(0)=U_{F_{\rm in}}T_{F_{\rm in}}G_{\rm in}=G_{\rm in}$.
Uniqueness of $Z$ gives uniqueness of $G$. Since the coefficients
and the data in \eqref{eq:ipe-slow} are real, the complex conjugate
of $G$ solves the same equation, so $G$ is real.

Finally, differentiating \eqref{eq:ipe-slow} gives
\[
 G_{tt}=-wG_{xt}-E^0G_{wt}-E^0_tG_w
            -F_{wt}\partial_xp_G-F_w\partial_xp_{G_t}.
\]
The first term is bounded in $H^2_r$ by the bound on $G_t$ in
$H^3_{r+1}$. For the last two terms we use
$\|p_G\|_{H^4_x}+\|p_{G_t}\|_{H^3_x}\le C_T$ and
\eqref{eq:ipe-regularity}. This proves \eqref{eq:ipe-slow-bound}.
\end{proof}


\subsection{The approximate solution}


We now construct the periodic functions of $\theta$ used in the
approximation. For a $2\pi$-periodic function $H$ we write
\[
 [H]_n=\frac1{2\pi}\int_0^{2\pi}H(\theta)e^{-in\theta}\,d\theta
 \qquad(n\in\mathbb Z).
\]
Thus $[H]_0$ is the average over one period in $\theta$, whereas
$\langle H\rangle_x$ is the spatial average. We refer to
$[H]_n e^{in\theta}$ as the harmonic of index $n$.
For a function of $t,x,\theta$ the chain rule gives
\[
 \frac{d}{dt}H(t,x,t/\delta)
   =\big(\partial_tH+\delta^{-1}\partial_\theta H\big)(t,x,t/\delta).
\]
In every partial derivative of a coefficient we keep its other
arguments fixed.

We seek an approximate field of the form
\begin{equation}\label{eq:ipe-field-approx}
 E^{\rm app}=\delta^{-1}e+E_1+\delta E_2 
\end{equation}
and look for a distribution of the form
$$
f^{\rm app} = 
F(t,x,w)+\delta H_1(t,x,w,\theta)+\delta^2H_2(t,x,w,\theta)
+\delta^3 H_3(t,x,w,\theta).
$$
We first explain how we determine $E_1$.


\subsubsection{The term of order $1$ in the electric field.}


In this section, we claim that $E_1$ must be of the form
\begin{equation}\label{eq:ipe-field-profile}
 \begin{aligned}
 E_1&=E^0+e e_x+D,\\
 D(t,x,\theta)&=D_c(t,x)\cos\theta+D_s(t,x)\sin\theta,
 \end{aligned}
 \end{equation}
 where $D_c$ and $D_s$ are two unknown functions such that
\begin{equation}\label{eq:ipe-Din}
 D_c(0)=-E^0(0)-A_\eps A_\eps',\qquad D_s(0)=(A_\eps B_\eps)' .
\end{equation}
To prove this claim, 
we substitute
\eqref{eq:ipe-field-approx} into \eqref{eq:ipe-oscillator} and
compare the coefficients of like powers of $\delta$. 
Since $e$ is independent of $t$ at fixed $\theta$ and
$e_{\theta\theta}=-e$, we obtain
\[
 \begin{aligned}
 &\big(1+\delta^2(\partial_t+\delta^{-1}\partial_\theta)^2\big)
             (\delta^{-1}e+E_1+\delta E_2)\\
 &\quad=(1+\partial_\theta^2)E_1
    +\delta\big((1+\partial_\theta^2)E_2+2E_{1,t\theta}\big) +\delta^2(E_{1,tt}+2E_{2,t\theta})+\delta^3E_{2,tt}.
 \end{aligned}
\]
For the leading distribution $F(t,x,v-b)$ we change variables to
$w=v-b$. Its first three moments are
\[
 \int \big(1,w+b,(w+b)^2\big)F(t,x,w)\,dw
       =\big(1,b,p_F+b^2\big)
\]
since $\rho_F=1$ and $j_F=0$. The first two terms in the
expansion of $\delta^2(E^{\rm app})^2/2$ are $e^2/2$ and
$\delta eE_1$. At order one we therefore obtain
\[
 (1+\partial_\theta^2)E_1=\partial_x \Bigl(p_F+b^2-\frac{e^2}{2} \Bigr).
\]
We compute $\partial_\theta(e^2/2)=-eb$ and
$\partial_\theta^2(e^2/2)=b^2-e^2$.
It follows that $E^0+\partial_x(e^2/2)$ solves this equation.
We may add a multiple of $\cos\theta$ and a multiple of
$\sin\theta$, since both functions solve
$(1+\partial_\theta^2)D=0$, which leads to \eqref{eq:ipe-field-profile}.

At $t=0$ the exact field is $\delta^{-1}A_\eps$ and the exact current
is $B_\eps$. Since
\[
 -\delta^2(\partial_t+\delta^{-1}\partial_\theta)E^{\rm app}
   =b-\delta E_{1,\theta}
    -\delta^2(E_{1,t}+E_{2,\theta})-\delta^3E_{2,t},
\]
we require $E_1(0,x,0)=E_{1,\theta}(0,x,0)=0$ to match the field
through order one and the current through order $\delta$.
At phase zero $e=A_\eps$, $b=B_\eps$ and $(e e_x)_\theta=-(A_\eps B_\eps)'$. This leads to \eqref{eq:ipe-Din}.
The equation at order $\delta$ will determine these coefficients
for $t>0$.


\subsubsection{The term of order \texorpdfstring{$\delta$}{δ} in the distribution.}


We now claim that we must choose
\begin{equation}\label{eq:ipe-first}
 H_1=G+e F_x+(D_\theta-e b_x-w e_x)F_w.
\end{equation}
For a function $H(t,x,w,\theta)$
we set
$\widetilde H(t,x,v)=H(t,x,v-b(x,t/\delta),t/\delta)$.
The chain rule gives
\[
 \begin{aligned}
 \partial_t\widetilde H&=H_t+\delta^{-1}H_\theta-\delta^{-1}eH_w,\\
 \partial_x\widetilde H&=H_x-b_xH_w,\qquad
 \partial_v\widetilde H=H_w .
 \end{aligned}
\]
The term $-\delta^{-1}eH_w$ cancels $\delta^{-1}eH_w$ from the
force. Thus $\partial_t+v\partial_x+E^{\rm app}\partial_v$ acts on
$H$ as
\begin{equation}\label{eq:ipe-transport}
 \delta^{-1}\partial_\theta+\mathcal D+\delta E_2\partial_w,\qquad
 \mathcal D=\partial_t+(w+b)\partial_x+
             \big(E_1-(w+b)b_x\big)\partial_w .
\end{equation}
The terms of order one in the transport equation are
$\partial_\theta H_1+\mathcal D F$. Using $\mathcal L F=0$
and \eqref{eq:ipe-field-profile}, we obtain
\[
 \mathcal D F=bF_x+(D-wb_x+e e_x-bb_x)F_w .
\]
We use $e_\theta=-b$, $D_{\theta\theta}=-D$ and
$(e b_x)_\theta=e e_x-b b_x$ to integrate
$\partial_\theta H_1=-\mathcal D F$. This leads to the choice \eqref{eq:ipe-first}.
In particular,
\[
 \partial_\theta H_1
 =-bF_x+\big(-D-e e_x+b b_x+w b_x\big)F_w
 =-\mathcal D F .
\]
We first check that \eqref{eq:ipe-first} gives the prescribed data.
At $t=\theta=0$,
\[
 D_\theta(0,x,0)-e(x,0)b_x(x,0)=(A_\eps B_\eps)'-A_\eps B_\eps'=B_\eps A_\eps' .
\]
Consequently \eqref{eq:ipe-gin} gives the exact identity
\begin{equation}\label{eq:ipe-match}
 F_{\rm in}(x,w)+\delta H_1(0,x,w,0)
                =f_{\varepsilon,\rm in}(x,w+B_\eps(x)).
\end{equation}

\subsubsection{The moments of $H_1$.}

The moments entering the field equation are taken with respect
to the original velocity $v=w+b$. For $i=1,2,3$ we define
\[
 (\rho_i,j_i,p_i)=\int\big(1,w+b,(w+b)^2\big)H_i\,dw .
\]
In computing the moments of \eqref{eq:ipe-first} we use
\[
 \begin{aligned}
 \int F_w\,dw&=0,&\int wF_w\,dw&=-1,\\
 \int w^2F_w\,dw&=0,&\int w^3F_w\,dw&=-3p_F .
 \end{aligned}
\]
For example,
\[
 \int w H_1\,dw
 =j_G+e\partial_x j_F-(D_\theta-e b_x)+2 e_x j_F
 =e b_x-D_\theta .
\]
We add $b\rho_1$ to get $j_1$. The zeroth and second moments
in $w$ follow from the same four integrals. We obtain
\begin{equation}\label{eq:ipe-first-mom}
 \begin{aligned}
 \rho_1&=e_x,\qquad
 j_1=b e_x+e b_x-D_\theta=-E_{1,\theta},\\
 \int w^2H_1\,dw&=p_G+e\partial_xp_F+3e_xp_F .
 \end{aligned}
\end{equation}
To compute $p_1$ we expand $(w+b)^2$ and use
$\int wH_1\,dw=j_1-b\rho_1$. This yields
\[
 \begin{aligned}
 p_1&=\int w^2H_1\,dw+2b j_1-b^2\rho_1\\
    &=p_G+eE^0+3e_xp_F+b^2e_x+2be b_x-2bD_\theta .
 \end{aligned}
\]
Subtracting $eE_1=eE^0+e^2e_x+eD$ gives
\begin{equation}\label{eq:ipe-stress}
 \begin{aligned}
 p_1-e E_1={}&p_G+3e_xp_F-2bD_\theta-eD
 +(b^2-e^2)e_x+2be b_x .
 \end{aligned}
\end{equation}

\subsubsection{Determination of $D$ and $E_2$.}

Comparing the coefficients of $\delta$ in
\eqref{eq:ipe-oscillator} gives
\begin{equation}\label{eq:next-field}
 (1+\partial_\theta^2)E_2
      =\partial_x(p_1-e E_1)-2\partial_t\partial_\theta E_1 .
\end{equation}
The $n$-th Fourier coefficient on the left is
$(1-n^2)[E_2]_n$. A periodic solution exists precisely when the
coefficients of indices $1$ and $-1$ on the right vanish. To
compute them, we rewrite the last two terms in \eqref{eq:ipe-stress}
using the real part of a complex product,
\[
 (b^2-e^2)e_x+2be b_x
   =-\Re\big((e+ib)^2(e_x+ib_x)\big)
   =-\Re\big((A_\eps+iB_\eps)^2(A_\eps'+iB_\eps')e^{3i\theta}\big).
\]
This expression contains only the harmonics of indices $\pm3$.
The products $bD_\theta$ and $eD$ have indices $0,\pm2$,
and $p_G$ is independent of $\theta$. Thus the only terms with
indices $\pm1$ are $3\partial_x(e_xp_F)$ and $-2D_{t\theta}$.
Their sum vanishes if and only if
\[
 2\partial_t D_\theta=3\partial_x(e_xp_F).
\]
Since $b_\theta=e$ and $[D]_0=0$, integration in $\theta$ gives
$2\partial_tD=3\partial_x(b_xp_F)$. Integrating in $t$ yields
\begin{equation}\label{eq:ipe-D}
 D(t,x,\theta)=D(0,x,\theta)+\frac32\int_0^t
                      \partial_x\big(b_x(x,\theta)p_F(\tau,x)\big)\,d\tau .
\end{equation}
In particular, the coefficients of $\cos\theta$ and $\sin\theta$
satisfy $2\partial_t D_c=3\partial_x(B_\eps'p_F)$ and
$2\partial_t D_s=3\partial_x(A_\eps'p_F)$.

We choose $[E_2]_{\pm1}=0$ and set
\[
 [E_2]_n=\frac{\partial_x[p_1-eE_1]_n
                     -2in\partial_t[E_1]_n}{1-n^2}
                   \qquad(n\ne\pm1).
\]
Both $E_1$ and $E_2$ have zero spatial mean for every phase.
Indeed, $E^0$, $e e_x$, $D(0)$ and $\partial_tD$ are spatial
derivatives. The formula for $[E_2]_n$ then gives the same
conclusion for $E_2$. For the averages in $\theta$ we use
$[e^2]_0=(A_\eps^2+B_\eps^2)/2$ and
$[bD_\theta]_0=-[b_\theta D]_0=-[eD]_0$. In particular,
$[-2bD_\theta-eD]_0=[eD]_0$, so
\begin{equation}\label{eq:ipe-mean-field}
 [E_1]_0=E^0+\tfrac14\partial_x(A_\eps^2+B_\eps^2),\qquad
 [E_2]_0=\partial_x\big(p_G+[eD]_0\big).
\end{equation}


\subsubsection{The second-order term in the distribution.}


We now turn to the study of $H_2$.
The coefficient of $\delta$ in the transport equation vanishes if
\begin{equation}\label{eq:second-kinetic}
 \partial_\theta H_2=-\mathcal D H_1-E_2F_w .
\end{equation}
Since the integral of a derivative of a periodic function over one
period is zero, the right-hand side must have zero phase average.
Conversely, when this average is zero, integrating in $\theta$
gives a periodic solution. We check this condition before choosing
the mean of $H_2$. For general $A_\eps$ and $B_\eps$,
\[
 [e b_x]_0=[(A_\eps\cos\theta-B_\eps\sin\theta)
               (A_\eps'\sin\theta+B_\eps'\cos\theta)]_0
           =\frac{A_\eps B_\eps'-B_\eps A_\eps'}2 .
\]
This term need not vanish.

The next lemma shows that 
the solvability condition for a periodic solution $H_2$ of \eqref{eq:second-kinetic}
is precisely the equation \eqref{eq:ipe-slow} for $G$, studied above.

\begin{lemma}\label{lem:ipe-average}
For $G$ given by \eqref{eq:ipe-slow} and $H_1$ by
\eqref{eq:ipe-first},
\[
 [\mathcal D H_1+E_2F_w]_0=0 .
\]
\end{lemma}

\begin{proof}
We separate the terms in $H_1$ that multiply derivatives of $F$.
Let
\[
 K=e\partial_x+k\partial_w,\qquad k=D_\theta-e b_x-w e_x .
\]
Then $H_1=G+KF$. Differentiating the two coefficients of $K$ gives
\[
 e_\theta=-b,\qquad
 k_\theta=-D-e e_x+b b_x+w b_x .
\]
Consequently $\mathcal D-\mathcal L=-e_\theta\partial_x-k_\theta\partial_w$.

We compute $[\mathcal D(KF)]_0$ in two steps. First we define
$\lambda=[b e_x]_0=-[e b_x]_0$. The last equality follows by
averaging $\partial_\theta(b b_x)=e b_x+b e_x$.
Since $[e]_0=[D_\theta]_0=0$ we have $[KF]_0=\lambda F_w$.
The identity $\mathcal L F_w=-F_x$ now gives
\[
 [\mathcal L(KF)]_0
 =\mathcal L(\lambda F_w)=w\lambda_x F_w-\lambda F_x .
\]
We next expand the remaining term. Since $e$ is independent of $w$,
\[
 \begin{aligned}
 (\mathcal D-\mathcal L)(KF)
  ={}&-e_\theta e_x F_x-(e_\theta k_x+k_\theta k_w)F_w\\
     &-\tfrac12\partial_\theta(e^2)F_{xx}
       -\partial_\theta(ek)F_{xw}
       -\tfrac12\partial_\theta(k^2)F_{ww}.
 \end{aligned}
\]
All coefficients on the second line have zero mean. The mean
of the coefficient of $F_x$ is $[b e_x]_0=\lambda$.
For the coefficient of $F_w$ we use
\[
 k_x=D_{\theta x}-e_x b_x-e b_{xx}-w e_{xx},
 \qquad k_w=-e_x .
\]
Substituting and expanding, we get
\[
 \begin{aligned}
 -e_\theta k_x-k_\theta k_w
   ={}&bD_{\theta x}-De_x-wb e_{xx}+wb_x e_x\\
      &-be b_{xx}-e(e_x)^2 .
 \end{aligned}
\]
Here $[b_x e_x]_0=[\partial_\theta(b_x^2/2)]_0=0$.
Each product on the second line contains three factors of indices
$\pm1$. Their sum of indices is odd, so these products have zero
mean. Finally, integration by parts in $\theta$ gives
\[
 [bD_{\theta x}-De_x]_0=-[eD_x+De_x]_0=-\partial_x[eD]_0,
 \qquad [b e_{xx}]_0=\lambda_x .
\]
Adding the two parts, we obtain
\[
 [\mathcal D(KF)]_0
 =w\lambda_x F_w-\lambda F_x
  +\lambda F_x-\big(w\lambda_x+\partial_x[eD]_0\big)F_w .
\]
The terms containing $\lambda$ and $\lambda_x$ cancel. Hence
\[
 [\mathcal D(KF)]_0=-\partial_x[eD]_0\,F_w .
\]
Since $G$ is independent of $\theta$, the identity
$\mathcal D-\mathcal L=-e_\theta\partial_x-k_\theta\partial_w$
gives $[\mathcal D G]_0=\mathcal L G$. We now use
\eqref{eq:ipe-mean-field} and \eqref{eq:ipe-slow} to obtain
\[
 \begin{aligned}
 \big[\mathcal D H_1+E_2F_w\big]_0
   &=\mathcal L G-\partial_x[eD]_0 F_w
                         +\partial_x(p_G+[eD]_0)F_w\\
   &=\mathcal L G+\partial_xp_G F_w=0 .
 \end{aligned}
\]
This also explains why the part of the initial perturbation in $X$
evolves according to \eqref{eq:ipe-slow}.
\end{proof}

By Lemma~\ref{lem:ipe-average}, the coefficients of $H_2$ of
nonzero index are given by
\[
 [H_2]_n=-\frac{[\mathcal D H_1+E_2F_w]_n}{in}
 \qquad(n\ne0).
\]
To determine $[H_2]_0$ we use the field equations. In
$\rho=1+\delta^2\partial_x E$ the coefficient of $\delta^2$ must
be $E_{1,x}$. In $j=-\delta^2\partial_t E$ it must be
$-E_{1,t}-E_{2,\theta}$. We therefore want
$[\rho_2]_0=[E_{1,x}]_0$ and $[j_2]_0=-[E_{1,t}]_0$.

We choose a real even function $\xi\in C_c^\infty(\mathbb R)$
of integral one. Its derivative satisfies
$\int\xi'\,dw=0$ and $\int w\xi'\,dw=-1$. These two functions
allow us to prescribe the density and first moment separately.
We set
\begin{equation}\label{eq:ipe-mean-h2}
 [H_2]_0=[E_{1,x}]_0\,\xi(w)
       +\big([E_{1,t}]_0+[bE_{1,x}]_0\big)\xi'(w).
\end{equation}
We verify that the resulting $H_2$ satisfies, for every $\theta$,
\begin{equation}\label{eq:ipe-second-mom}
 \rho_2=E_{1,x},\qquad j_2=-E_{1,t}-E_{2,\theta}.
\end{equation}
The two coefficients of $\partial_x$ and $\partial_w$ in
$\mathcal D$ satisfy
\[
 \partial_x(w+b)+\partial_w\big(E_1-(w+b)b_x\big)=b_x-b_x=0 .
\]
Thus, for any sufficiently decaying $H$,
$\int\mathcal D H\,dw=\partial_t\int H\,dw+
\partial_x\int(w+b)H\,dw$. We integrate
\eqref{eq:second-kinetic} in $w$ and use $\int F_w\,dw=0$ to get
\[
 \partial_\theta\rho_2=-\partial_t\rho_1-\partial_x j_1
             =\partial_\theta E_{1,x}
\]
by \eqref{eq:ipe-first-mom}, since $\partial_t e=0$ at fixed phase.
The phase averages agree by \eqref{eq:ipe-mean-h2}, proving
$\rho_2=E_{1,x}$. For the current, we compute
\[
 \begin{aligned}
 \partial_\theta j_2
    &=e\rho_2+\int(w+b)\partial_\theta H_2\,dw,\\
 \mathcal D(w+b)&=(w+b)b_x+E_1-(w+b)b_x=E_1,\\
 \int(w+b)\mathcal D H_1\,dw
    &=\partial_t j_1+\partial_x p_1-E_1\rho_1 .
 \end{aligned}
\]
Using $\int(w+b)F_w\,dw=-1$ in \eqref{eq:second-kinetic} now gives
\[
 \begin{aligned}
 \partial_\theta j_2
 &=e\rho_2-\partial_t j_1-\partial_x p_1+E_1\rho_1+E_2
 =E_2-\partial_x(p_1-eE_1)+E_{1,t\theta}\\
 &=-\partial_\theta(E_{1,t}+E_{2,\theta}),
 \end{aligned}
\]
where the last equality follows from \eqref{eq:next-field}.
It remains to compute the constant of integration in $\theta$.
By \eqref{eq:ipe-mean-h2} and the first moment of $\xi'$,
\[
 \begin{aligned}
 \big[j_2\big]_0
  &=\int w[H_2]_0\,dw+[b\rho_2]_0
  =-[E_{1,t}]_0-[bE_{1,x}]_0+[bE_{1,x}]_0=-[E_{1,t}]_0 .
 \end{aligned}
\]
This proves \eqref{eq:ipe-second-mom}.


\subsection{Construction of the approximate solution}


We now combine the previous constructions.
The field $\delta E_2$ contributes $\delta^3 E_{2,x}$ to the
density required by Poisson's equation. We supply exactly this
density by taking $H_3=E_{2,x}\xi(w)$. Our approximation is
\begin{equation}\label{eq:ipe-pair}
 \begin{aligned}
 f^{\rm app}(t,x,v)&=F(t,x,w)+\delta H_1(t,x,w,\theta)\\
                 &\quad+\delta^2 H_2(t,x,w,\theta)+\delta^3 H_3(t,x,w,\theta),\\
 E^{\rm app}(t,x)&=\delta^{-1}e(x,\theta)
                       +E_1(t,x,\theta)+\delta E_2(t,x,\theta),
 \end{aligned}
\end{equation}
where $\theta=t/\delta$ and $w=v-b(x,\theta)$. 
We define
\[
 \begin{aligned}
 W_b(t,x,v)&=W(t,x,v-b_\varepsilon(t,x)),\\
 \|h\|_{W_b}^2&=\iint W_b(t,x,v)|h(x,v)|^2\,dv\,dx .
 \end{aligned}
\]
We also write 
$$
\|h(x,\cdot)\|_{L^2(W_b\,dv)}^2 =\int W_b(t,x,v)|h(x,v)|^2\,dv.
$$
Since $b_\varepsilon$ is
uniformly bounded, \eqref{eq:ipe-weight} gives
$C_T^{-1}\|h\|_{L^2_r}\le\|h\|_{W_b}\le C_T\|h\|_{L^2_r}$.

\begin{lemma}\label{lem:strong-comparison}
The pair \eqref{eq:ipe-pair} satisfies
\[
 \rho_{f^{\rm app}}=1+\delta^2\partial_x E^{\rm app},\qquad
 \langle E^{\rm app}\rangle_x=0 .
\]
We denote the errors in the Vlasov equation and in the evolution
equation for the field by $R_f$ and $R_A$, respectively. We
differentiate the functions of $(t,x,v)$ in \eqref{eq:ipe-pair}
after substituting $\theta=t/\delta$ and define
\[
 R_f=(\partial_t+v\partial_x+E^{\rm app}\partial_v)f^{\rm app},
 \qquad R_A=\delta^2\partial_t E^{\rm app}+J_{f^{\rm app}} .
\]
Uniformly on $[0,T]$ we have
\begin{equation}\label{eq:ipe-errors}
 \|R_f\|_{W_b}\le C_T\delta^2,\qquad
 \|R_A\|_{L^2_x}\le C_T\delta^3
\end{equation}
and, with $F$ and $F_w$ evaluated at $(t,x,v-b_\varepsilon)$,
\begin{equation}\label{eq:ipe-comparison}
 \begin{aligned}
 \|f^{\rm app}-F\|_{W_b}
 +\sup_x\|\partial_v f^{\rm app}-F_w\|_{L^2(W_b\,dv)}
     &\le C_T\delta,\\
 \|E^{\rm app}-\delta^{-1}e_\varepsilon\|_{L^\infty_x}
     &\le C_T .
 \end{aligned}
\end{equation}
At $t=0$,
\begin{equation}\label{eq:ipe-initial-error}
 \|f_{\varepsilon,\rm in}-f^{\rm app}(0)\|_{W_b(0)}
  +\delta\|E_\varepsilon(0)-E^{\rm app}(0)\|_{L^2_x}\le C_T\delta^2 .
\end{equation}
\end{lemma}

\begin{proof}
The moments of $H_3$ are $\rho_3=E_{2,x}$ and $j_3=bE_{2,x}$.
By \eqref{eq:ipe-first-mom} and \eqref{eq:ipe-second-mom},
\[
 \begin{aligned}
 \rho_{f^{\rm app}}&=1+\delta e_x+\delta^2 E_{1,x}+\delta^3 E_{2,x},\\
 j_{f^{\rm app}}&=b-\delta E_{1,\theta}
        -\delta^2(E_{1,t}+E_{2,\theta})+\delta^3 bE_{2,x}.
 \end{aligned}
\]
The first identity gives $\rho_{f^{\rm app}}=1+\delta^2\partial_xE^{\rm app}$.
We also have
\[
 \delta^2\partial_tE^{\rm app}
 =-b+\delta E_{1,\theta}+\delta^2(E_{1,t}+E_{2,\theta})
                    +\delta^3E_{2,t}.
\]
Since $b,E_1,E_2$ have zero spatial mean, only the last term of
$j_{f^{\rm app}}$ can have a nonzero spatial mean. We subtract this
mean to compute $J_{f^{\rm app}}$ and obtain
\[
 R_A=\delta^3\big(E_{2,t}+bE_{2,x}-\langle bE_{2,x}\rangle_x\big).
\]
For the distribution we apply \eqref{eq:ipe-transport} to
$F+\delta H_1+\delta^2H_2+\delta^3 H_3$. The terms of orders
$\delta^{-1}$, $1$ and $\delta$ vanish since
\[
 \partial_\theta F=0,\qquad
 \partial_\theta H_1+\mathcal D F=0,\qquad
 \partial_\theta H_2+\mathcal D H_1+E_2F_w=0 .
\]
The remaining terms give
\begin{equation}\label{eq:ipe-Rf}
\begin{aligned}
R_f={}&\delta^2(\mathcal D H_2+E_2\partial_wH_1+\partial_\theta H_3)
+\delta^3(\mathcal D H_3+E_2\partial_wH_2)
+\delta^4 E_2\partial_wH_3 .
\end{aligned}
\end{equation}
We now estimate these terms. In all the following bounds we take
the supremum over $0\le t\le T$ and $0\le\theta\le2\pi$. Each
function of $\theta$ is a finite sum of $e^{in\theta}$ with $|n|$
bounded independently of $\varepsilon$. Differentiation multiplies
each coefficient by $in$, and taking a periodic primitive of zero
mean divides each coefficient of nonzero index by $in$. Thus both
operations preserve uniform bounds.

We differentiate \eqref{eq:ipe-D} at fixed $\theta$ to obtain
\[
 \partial_tD=\tfrac32\partial_x(b_xp_F),\qquad
 \partial_{tt}D=\tfrac32\partial_x(b_x\partial_t p_F).
\]
The functions $b_x$
and $e_x$ are bounded in $H^6_x$ by \eqref{eq:ipe-amp-bound}.
Together with \eqref{eq:ipe-Din}, \eqref{eq:ipe-field-profile}
and \eqref{eq:ipe-regularity}, these bounds give
\[
 \|E_1\|_{H^5_x}+\|E_{1,t}\|_{H^5_x}+\|E_{1,tt}\|_{H^4_x}\le C_T .
\]
From \eqref{eq:ipe-first} and \eqref{eq:ipe-slow-bound} we get
\[
 \|H_1\|_{H^4_{r+2}}+\|H_{1,t}\|_{H^3_{r+1}}
                          +\|H_{1,tt}\|_{H^2_r}\le C_T .
\]
For instance, the contribution of $w e_x F_w$ is bounded by
$C\|e_x\|_{H^5_x}\|F\|_{H^5_{r+3}}$ in $H^4_{r+2}$. For its time
derivatives the same calculation uses $F_t$ in $H^4_{r+2}$ and
$F_{tt}$ in $H^3_{r+1}$. Taking the second moment against
$(w+b)^2$ yields $\|p_1\|_{H^4_x}+\|p_{1,t}\|_{H^3_x}\le C_T$.
Hence \eqref{eq:next-field} and our choice $[E_2]_{\pm1}=0$ give
\[
 \|E_2\|_{H^3_x}+\|E_{2,t}\|_{H^2_x}\le C_T.
\]
For $H_2$ we estimate the right-hand side of
\eqref{eq:second-kinetic}. In particular, the two factors
containing $w$ in $\mathcal D$ satisfy
\[
 \|w\partial_x H_1\|_{H^3_{r+1}}
 +\|w b_x\partial_w H_1\|_{H^3_{r+1}}
 \le C_T\|H_1\|_{H^4_{r+2}} .
\]
All the other terms of $\mathcal D H_1+E_2F_w$ are bounded in
$H^3_{r+1}$ by the estimates just proved. Its time derivative is
\[
 \mathcal D H_{1,t}+E_{1,t}\partial_w H_1
                  +E_{2,t} F_w+E_2F_{wt},
\]
which is bounded in $H^2_r$. Integration in $\theta$, the formula
\eqref{eq:ipe-mean-h2} for the mean and $H_3=E_{2,x}\xi$ give
\[
 \|H_2\|_{H^3_{r+1}}+\|H_{2,t}\|_{H^2_r}
   +\|H_3\|_{H^2_{r+1}}+\|H_{3,t}\|_{H^1_r}\le C_T .
\]
In particular, $\mathcal D H_2$ and $\mathcal D H_3$ are bounded
in $L^2_r$. The bounds for $E_2$ and the formulas for $R_A,R_f$
prove \eqref{eq:ipe-errors}. For \eqref{eq:ipe-comparison}, we use
\[
 \sup_x\|\partial_w H_i(x,\cdot)\|_{L^2_r(dw)}
   \le C\|\partial_w H_i\|_{H^1_x L^2_r(dw)}
   \le C\|H_i\|_{H^2_r},\qquad 1\le i\le3 .
\]
Finally, at $t=0$ we have $w=v-B_\eps$. By \eqref{eq:ipe-match} and
$E_1(0,x,0)=0$,
\[
 \begin{aligned}
 f_{\varepsilon,\rm in}-f^{\rm app}(0)
 &=-\delta^2 H_2(0,x,w,0)-\delta^3 H_3(0,x,w,0),\\
 E_\varepsilon(0)-E^{\rm app}(0)&=-\delta E_2(0,x,0).
 \end{aligned}
\]
The bounds above give \eqref{eq:ipe-initial-error}.
\end{proof}

\subsection{The energy estimate and convergence}

We now compare the exact solution with \eqref{eq:ipe-pair}.
Han-Kwan and Hauray~\cite{HanKwanHauray} used an energy estimate
after translation in velocity near a homogeneous equilibrium.
Here the weight depends on the solution $F(t,x,\cdot)$ of the
constrained system. We show how the translation cancels the term
of order $\delta^{-1}$ in the equation for $W_b$ and how the
choice of $W$ cancels the current in the energy identity.

\begin{proof}[Completion of the proof of Theorem~\ref{theononlinear}]
We set
\[
 h=f_\varepsilon-f^{\rm app},\qquad d=E_\varepsilon-E^{\rm app},
 \qquad Y^2=\iint W_b h^2\,dv\,dx+\delta^2\int d^2\,dx .
\]
We write 
$$
D_\varepsilon=\partial_t+v\partial_x+E_\varepsilon\partial_v.
$$
By definition of $R_f$ we have
$$
D_\varepsilon f^{\rm app}=R_f+d\,\partial_v f^{\rm app}.
$$
We subtract the two Vlasov equations, the two evolution equations
for the field and the two Poisson equations. Using
$J_{f_\varepsilon}=j_{f_\varepsilon}$, we obtain
\begin{equation}\label{eq:ipe-difference}
 D_\varepsilon h=-d\,\partial_v f^{\rm app}-R_f,\qquad
 \delta^2\partial_t d=-J_h-R_A,\qquad \rho_h=\delta^2\partial_xd .
\end{equation}
In the variable $w=v-b_\varepsilon(t,x)$ we have
\[
 \begin{aligned}
 D_\varepsilon w
 &=E_\varepsilon-\partial_t b_\varepsilon
                  -v\partial_x b_\varepsilon
                  =\delta^{-1} e_\varepsilon+E_1+\delta E_2+d
                   -\delta^{-1}e_\varepsilon-v b_x\\
 &=E_1+\delta E_2+d-v b_x .
 \end{aligned}
\]
The two large terms have canceled. The chain rule gives
\[
 \begin{aligned}
 D_\varepsilon\log W_b
  ={}&(\partial_t+v\partial_x)\log W(t,x,w)\\
     &+\big(E_1+\delta E_2+d-v b_x\big)\partial_w\log W(t,x,w),
 \end{aligned}
\]
where the time and spatial derivatives of $W$ are taken at fixed $w$.
Since $|v|\le |w|+\|b\|_\infty$, \eqref{eq:ipe-weight} gives
\begin{equation}\label{eq:ipe-log}
 |D_\varepsilon W_b|\le C_T(1+\|d\|_{L^\infty_x})W_b .
\end{equation}
We next differentiate the two terms of $Y^2$. The vector field
$(v,E_\varepsilon)$ has zero divergence in $(x,v)$. By integration
by parts,
\[
 \begin{aligned}
 \frac12\frac{d}{dt}\iint W_b h^2\,dv\,dx
  &=\frac12\iint(D_\varepsilon W_b)h^2\,dv\,dx\\
  &\quad-\iint W_b h\,d\,\partial_v f^{\rm app}\,dv\,dx
         -\iint W_b hR_f\,dv\,dx,\\
 \frac{\delta^2}{2}\frac{d}{dt}\int d^2\,dx
  &=-\int dJ_h\,dx-\int dR_A\,dx .
 \end{aligned}
\]
We split $\partial_v f^{\rm app}=F_w+(\partial_v f^{\rm app}-F_w)$.
For the first term we use the identity
$W_b F_w=-(v-b-u_*)$. It gives
\[
 -\iint W_b h\,d\,F_w\,dv\,dx
 =\int d\,j_h\,dx-\int(b+u_*)d\,\rho_h\,dx .
\]
The field has zero mean, so $\int dJ_h\,dx=\int d\,j_h\,dx$.
The two integrals involving $j_h$ cancel. In the remaining term
we substitute $\rho_h=\delta^2\partial_xd$ and integrate by parts,
\[
 -\int(b+u_*)d\,\rho_h\,dx
 =-\frac{\delta^2}{2}\int(b+u_*)\partial_x(d^2)\,dx
 =\frac{\delta^2}{2}\int\partial_x(b+u_*)d^2\,dx .
\]
We have proved the identity
\begin{equation}\label{eq:ipe-energy}
 \begin{aligned}
 \frac12\frac{dY^2}{dt}
 ={}&\frac12\iint(D_\varepsilon W_b)h^2\,dv\,dx
       +\frac{\delta^2}{2}\int\partial_x(b+u_*)d^2\,dx\\
    &-\iint W_b h\,d\,(\partial_v f^{\rm app}-F_w)\,dv\,dx\\
    &-\iint W_b h R_f\,dv\,dx-\int d R_A\,dx .
 \end{aligned}
\end{equation}
To justify the integrations by parts, we first multiply the kinetic
integrands by $\chi(v/R)$, where $\chi$ is smooth, compactly
supported and equal to one on $[-1,1]$. The additional term is
bounded by $C R^{-1}\|E_\varepsilon\|_\infty\|h\|_{W_b}^2$.
For fixed $\varepsilon$ the bounds on the transported initial data
and Lemma~\ref{lem:strong-comparison} allow us to send $R$ to
infinity.

By Cauchy--Schwarz in $v$ and then in $x$, the absolute value of
the second line in \eqref{eq:ipe-energy} is at most
\[
 \|h\|_{W_b}\|d\|_{L^2_x}
     \sup_x\|\partial_v f^{\rm app}-F_w\|_{L^2(W_b\,dv)}
 \le C_T\delta\|h\|_{W_b}\|d\|_{L^2_x}\le C_TY^2 .
\]
In the last line we use $\|d\|_{L^2_x}\le Y/\delta$ to get the
bound
\[
 Y\big(\|R_f\|_{W_b}+\delta^{-1}\|R_A\|_{L^2_x}\big)
       \le C_T\delta^2 Y .
\]
The first line is bounded by
$C_T(1+\|d\|_{L^\infty_x})Y^2$ by \eqref{eq:ipe-log} and the
bounds on $b_x$ and $\partial_x u_*$. Combining the three
estimates with \eqref{eq:ipe-initial-error}, we obtain
\begin{equation}\label{eq:ipe-est}
 Y'\le C_T(1+\|d\|_{L^\infty_x})Y+C_T\delta^2,\qquad
 Y(0)\le C_T\delta^2 .
\end{equation}
To justify division by $Y$ at its zeros, we first differentiate
$(Y^2+\eta^2)^{1/2}$ for $\eta>0$ and pass to the limit in the
integrated inequality as $\eta\downarrow0$.

It remains to estimate $\|d\|_{L^\infty_x}$. Cauchy--Schwarz gives
\[
 |\rho_h(x)|^2\le\left(\int W_b^{-1}\,dv\right)
                        \int W_b h^2\,dv .
\]
By \eqref{eq:ipe-weight} the first factor is bounded by
$C_T\int\langle w\rangle^{-2r}\,dw<\infty$. Thus
\[
 \|\partial_xd\|_{L^2_x}=\delta^{-2}\|\rho_h\|_{L^2_x}
       \le C_T\delta^{-2}Y,\qquad
 \|d\|_{L^2_x}\le\delta^{-1}Y .
\]
Since $d$ is real, continuous and of zero mean, for each $t$ there
is a point $x_0$ with $d(t,x_0)=0$. For every $x$ we have
\[
 |d(t,x)|^2
 =2\int_{x_0}^x d(t,y)\partial_y d(t,y)\,dy
 \le 2\|d(t)\|_{L^2_x}\|\partial_xd(t)\|_{L^2_x}.
\]
It follows that
\begin{equation}\label{eq:ipe-bootstrap}
 \|d\|_{L^\infty_x}\le C\|d\|_{L^2_x}^{1/2}
                  \|\partial_xd\|_{L^2_x}^{1/2}
             \le C_T\delta^{-3/2}Y .
\end{equation}
At $t=0$ the right-hand side is at most $C_T\delta^{1/2}$.
We choose $\delta$ small enough that this is less than $1/2$.
If $\|d(t)\|_{L^\infty_x}$ were to reach $1$ for the first time
at $t_1\le T$, then \eqref{eq:ipe-est} would imply
\[
 Y(t)\le e^{2C_Tt}\big(Y(0)+C_Tt\delta^2\big)
       \le C'_T\delta^2,\qquad 0\le t\le t_1 .
\]
Inserting this bound in \eqref{eq:ipe-bootstrap} at $t=t_1$ gives
$1\le C''_T\delta^{1/2}$, which is impossible for small $\delta$.
We conclude that the bound for $Y$ holds throughout $[0,T]$.
Using the equivalence of the two weighted norms we have proved
\begin{equation}\label{eq:ipe-final-bound}
 \sup_{0\le t\le T}
 \big(\|f_\varepsilon-f^{\rm app}\|_{L^2_r}
      +\delta\|E_\varepsilon-E^{\rm app}\|_{L^2_x}\big)
 \le C_T\delta^2 .
\end{equation}
We return to the translated distribution. At $v=w+b_\varepsilon$
we have
\[
 \begin{aligned}
 &f_\varepsilon(t,x,w+b_\varepsilon)-F(t,x,w)\\
 &\quad=h(t,x,w+b_\varepsilon)
             +\delta H_1+\delta^2 H_2+\delta^3 H_3 .
 \end{aligned}
\]
The first term is bounded in $L^2_r(dx\,dw)$ by $C_T\delta^2$,
since $\langle w\rangle$ and $\langle w+b_\varepsilon\rangle$
are uniformly comparable. The other three terms have norm at
most $C_T\delta$ by \eqref{eq:ipe-comparison}. This proves
\eqref{eq:ipe-result}. For the field,
$E_\varepsilon-\delta^{-1}e_\varepsilon-E_1=d+\delta E_2$, so
\[
 \sup_{0\le t\le T}
 \|E_\varepsilon-\delta^{-1}e_\varepsilon-E_1(t,x,t/\delta)\|_{L^2_x}
 \le C_T\delta ,
\]
where $E_1$ is given by \eqref{eq:ipe-field-profile},
\eqref{eq:ipe-Din} and \eqref{eq:ipe-D}. Multiplying by $\delta$
and using boundedness of $E_1$ gives the first bound in
\eqref{eq:ipe-field-result}. Finally,
\[
 \int vF(t,x,v-b_\varepsilon)\,dv
  =\int(w+b_\varepsilon)F(t,x,w)\,dw=b_\varepsilon .
\]
We make the same change of variables in $j_{f_\varepsilon}$
and subtract the two integrals. This gives
\[
 j_{f_\varepsilon}-b_\varepsilon
 =\int (w+b_\varepsilon)
 \big(f_\varepsilon(t,x,w+b_\varepsilon)-F(t,x,w)\big)\,dw .
\]
Since $b_\varepsilon$ is bounded and $r>3/2$, the integral
$\int (w+b_\varepsilon)^2\langle w\rangle^{-2r}\,dw$ is bounded
uniformly in $t,x$ and $\varepsilon$. By \eqref{eq:ipe-mom} and
Cauchy--Schwarz in $w$, we obtain
\[
 \thickmuskip=4mu
 \begin{aligned}
 \|\varepsilon\partial_t E_\varepsilon+b_\varepsilon\|_{L^2_x}
  &=\|j_{f_\varepsilon}-b_\varepsilon\|_{L^2_x}
  \le C_T\|f_\varepsilon(t,x,v+b_\varepsilon)-F(t,x,v)\|_{L^2_r}
   \le C_T\delta .
 \end{aligned}
\]
This proves \textup{(iii)}.
\end{proof}


\section{Loss of Sobolev convergence for a standing wave}
\label{sec:strong-concentration}


We now prove Theorem~\ref{thm:standing-wave}.
Let us first outline the proof. For this particular choice of initial data,
at leading order,
$$
E_\eps \approx \frac{\alpha}{2\sqrt{\eps}} \Bigl[
\sin \Bigl( x - \frac{t}{\sqrt{\eps}} \Bigr)
+ \sin \Bigl( x + \frac{t}{\sqrt{\eps}} \Bigr) \Bigr].
$$
Let us consider
a particle with a bounded velocity $\tilde v $ and a position $\tilde x$ in a frame moving with
the velocity $\eps^{-1/2}$. This particle 
 sees the electric field
$\frac{\alpha}{2}\eps^{-1/2}\sin\tilde x$, up to an electric field which oscillates with frequencies $\pm 2 \eps^{-1/2}$.
Up to an oscillatory corrector, its position behaves like
$$
\frac{d^2y}{dt^2} = \frac{\alpha}{2}\eps^{-1/2} \sin y.
$$
The change of time scale $t = \eps^{1/4}\tau$ gives 
$$
\frac{d^2y}{d\tau^2} = \frac{\alpha}{2}\sin y.
$$
Thus, on the time scale $\eps^{1/4}$, at leading order, the particle behaves like a pendulum.
We then exploit the exponential separation of trajectories
near the hyperbolic equilibrium of the pendulum.

Let us detail these ideas, starting with a study of the electric field.


\subsection{The electric field and the current}


The function $M_q$ has a nondegenerate maximum at zero and
\[
 \partial_v^j \Bigl( M_q-c_q|v|^{-q} \Bigr) = O(|v|^{-q-2-j})
 \qquad (|v|\to\infty).
\]
Thus all the assumptions of Theorem~\ref{theononlinear} hold.
In particular, \eqref{eq:ipe-result} gives the first estimate
on some interval $[0,T]$. We shall take $T_*\le T$.

We first derive two consequences of Section~\ref{sec:ill-data}.
By \eqref{eq:ipe-bootstrap} and the bound $Y\le C_T\delta^2$
proved there,
\[
 \|E_\varepsilon-E^{\rm app}\|_{L^\infty_x}
 \le C_T\delta^{1/2}.
\]
Together with \eqref{eq:ipe-comparison} this in particular gives
\begin{equation}\label{eq:standing-field}
 \|E_\varepsilon-\partial_t b_\varepsilon\|_{L^\infty_x}
 \le C_T,\qquad
 \partial_t b_\varepsilon
 =\frac{\alpha}{\delta}\sin x\cos(t/\delta).
\end{equation}
Let $(X,V)$ be a characteristic of the exact solution and let
\[
 w=V-b_\varepsilon(t,X).
\]
By \eqref{eq:standing-field},
\[
 |\partial_t w|=|E_\varepsilon-\partial_t b_\varepsilon
                 -V\partial_x b_\varepsilon|
 \le C_T(1+|w|).
\]
Since $M_q'(w)/M_q(w)=-qw/(1+w^2)$, we obtain
\[
 \left|\frac{d}{dt}\log M_q(w)\right|\le C_T .
\]
Consequently,
\[
 e^{-C_Tt}\le
 \frac{M_q(w(0))}{M_q(w(t))}
 \le e^{C_Tt}.
\]
Using $b_\varepsilon(0,x)=0$ and transporting
\eqref{eq:standing-data} along this characteristic gives
\[
 \left|\frac{f_\varepsilon(t,x,v)}
 {M_q(v-b_\varepsilon(t,x))}-1\right|
 \le C_T(t+\delta).
\]
The first moment of $M_q(v-b_\varepsilon)$ is $b_\varepsilon$.
Integrating the last estimate against
$|v|M_q(v-b_\varepsilon)$ gives the first bound below.
The second follows by Cauchy--Schwarz from
\eqref{eq:ipe-result}.
\begin{equation}\label{eq:standing-current}
 \|j_{f_\varepsilon}-b_\varepsilon\|_{L^\infty_x}
 \le C_T(t+\delta),\qquad
 \|j_{f_\varepsilon}-b_\varepsilon\|_{L^2_x}
 \le C_T\delta .
\end{equation}


\subsection{Characteristics near a resonant velocity}


In this section, using changes of variables, we recover a perturbation of the classical pendulum equation.
%
The leading electric field is the sum of two traveling waves,
\[
 \partial_t b_\varepsilon
 =\frac{\alpha}{2\delta}
 \Bigl[ \sin \Bigl(x- \frac{t}{\delta} \Bigr) + \sin \Bigl(x+ \frac{t}{\delta} \Bigr)\Bigr].
\]
We study the characteristics near the velocity $\eps^{-1/2}$
of the first wave. We use the time $\tau=t/\eps^{1/4}$ and write
\[
 X=Y+ \frac{\tau}{\eps^{1/4}},
 \qquad
 V=\frac{1}{\eps^{1/2}} +  \frac{U}{\eps^{1/4}} .
\]
With primes denoting derivatives in $\tau$, we have
\[
 Y'=U,\qquad U'=\delta E_\varepsilon(\eps^{1/4}\tau,X).
\]
In particular, by \eqref{eq:standing-field},
\[
 U'=\frac{\alpha}{2}\sin Y + \frac{\alpha}{2} \sin \Bigl(Y+2 \frac{\tau}{\eps^{1/4}} \Bigr) +O(\delta).
\]
The second term oscillates rapidly. 
We thus introduce another change of velocity and define
\[
 \Psi=\partial_x^{-1}(\delta E_\varepsilon),\qquad
 D_*=\partial_x^{-1}(j_{f_\varepsilon}-b_\varepsilon).
\]
The field and the current have zero spatial mean.
By \eqref{eq:standing-field} and \eqref{eq:standing-current},
\begin{equation}\label{eq:standing-primitives}
 \|\Psi\|_{W^{1,\infty}_x}\le C_T,\qquad
 \|D_*\|_\infty\le C_T\delta,\qquad
 \|\partial_x D_*\|_\infty\le C_T(t+\delta).
\end{equation}
By \eqref{eq:ipe-mom},
\[
 \delta\partial_t\Psi
 =-\partial_x^{-1}j_{f_\varepsilon}.
\]
Using $X'=U+1/\eps^{1/4}$ and $\Psi_x=\delta E_\varepsilon$,
we obtain
\[
\begin{aligned}
& \frac{d}{d\tau}
 \left(U+\frac{\eps^{1/4}}{2}U^2 -\eps^{1/4}\Psi(\eps^{1/4}\tau,X)\right)
 \\
 \qquad 
 &=(1+\eps^{1/4} U)\delta E_\varepsilon
       -\eps^{1/2}\partial_t\Psi
       -\eps^{1/4} \Bigl( U+ \frac{1}{\eps^{1/4}} \Bigr)\partial_x\Psi\\
 &\qquad=(\partial_x^{-1}j_{f_\varepsilon})(\eps^{1/4}\tau,X)
\end{aligned}
\]
and
\[
 \begin{aligned}
 (\partial_x^{-1}b_\varepsilon)(\eps^{1/4}\tau,X)
 &=-\alpha\cos\Bigl(Y+ \frac{\tau}{\eps^{1/4}} \Bigr)\sin \Bigl( \frac{\tau}{\eps^{1/4}} \Bigr)
 \\
 &=\frac{\alpha}{2} \Bigl[\sin Y-\sin\Bigl(Y+2\frac{\tau}{\eps^{1/4}}\Bigr)\Bigr].
 \end{aligned}
\]
We then define the corrected velocity $W$ by 
\begin{equation} \label{defiW}
 W=U+\frac{\eps^{1/4}}{2}U^2-\eps^{1/4}\Psi(\eps^{1/4}\tau,X)
 -\frac{\alpha}{4}\eps^{1/4}\cos\Bigl(Y+2\frac{\tau}{\eps^{1/4}}\Bigr) ,
\end{equation}
which leads to the system
\begin{equation}\label{eq:standing-system}
 \begin{aligned}
Y'&=U,\\
 W'&=\frac{\alpha}{2}\sin Y+D_*(\eps^{1/4}\tau,X)
+\frac{\alpha}{4}\eps^{1/4} U\sin\Bigl(Y+2\frac{\tau}{\eps^{1/4}}\Bigr),
 \end{aligned}
\end{equation}
which is a perturbation of the classical pendulum equation.
The origin is a hyperbolic equilibrium of the unperturbed pendulum equation.
Moreover, \eqref{eq:standing-primitives} allows us to control
the first derivatives of the perturbation for small physical
times, uniformly in $\varepsilon$.


\subsection{Two characteristics with the same final velocity}


Let $\omega=\sqrt{\alpha / 2}$ and $\lambda=\omega/2$.

\begin{lemma}\label{lem:standing-concentration}
There exist $T_*,\nu_0,c,C>0$ such that for all sufficiently
small $\delta$, all $2\eps^{1/4}\le t\le T_*$ and every
\[
 v=\delta^{-1}+ \frac{\nu}{\eps^{1/4}},\qquad |\nu|\le\nu_0,
\]
there are two points $x_\pm$ satisfying
\begin{equation}\label{eq:standing-concentration}
 \begin{aligned}
 {\rm dist}_{\mathbb T}(x_+,x_-)
     &\le C e^{-\lambda t/\eps^{1/4}},\\
 |f_\varepsilon(t,x_+,v)-f_\varepsilon(t,x_-,v)|
     &\ge c\delta^{q+1/2}.
 \end{aligned}
\end{equation}
\end{lemma}

\begin{proof}

Let $S=t/\eps^{1/4}$ be the final time in the rescaled variable. We will prove the existence
and study the properties of a characteristic $(Y,U)$ with initial position $a$ and final velocity $\nu$
\begin{equation} \label{BC}
 Y(0)=a,\qquad U(S)=\nu.
\end{equation}
Note that the position and the velocity are not imposed at the same time.

\smallskip

\noindent\emph{Change of variables.}
We now write a system for $(Y,W)$ instead of $(Y,U)$.
Near the origin the change of velocity gives
\[
 U-W=O(\eps^{1/4}),\qquad U_W=(1+\eps^{1/4} U)^{-1},
 \qquad U_Y=O(\eps^{1/4}).
\]
Indeed, the last estimate follows from the uniform bound
on $\partial_x\Psi$.

Let $P=(Y,W)$ and $LP=(W,\frac{\alpha}{2}Y)$. We obtain from
\eqref{eq:standing-system}
$$
P' = LP +N(\tau,P),
$$
where
\[
 \begin{aligned}
 N_1&=U-W,\\
 N_2&=\frac{\alpha}{2}(\sin Y-Y)+D_*(\eps^{1/4}\tau,X)
                     +\frac{\alpha\eps^{1/4}}{4}U\sin\Bigl(Y+2\tau/\eps^{1/4}\Bigr) .
 \end{aligned}
\]
We bound $N$ and study the final condition $W(S)$.
For $|P|\le r_0<1$ and $\eps^{1/4}\tau\le T_*$,
\eqref{eq:standing-primitives} gives
\begin{equation}\label{eq:standing-small}
 |N(\tau,0)|\le C_T\eps^{1/4},\qquad
 |\partial_P N(\tau,P)|\le C_T(r_0^2+T_*+\eps^{1/4})
\end{equation}
since $\cos Y-1=O(r_0^2)$ and the derivative of $D_*$ is
bounded by $C_T(T_*+\delta)$.

The final condition reads $W(S)=b_\nu(Y(S))$, where
\begin{equation} \label{defibnu}
 b_\nu(y)=\nu+\frac{\eps^{1/4}}{2}\nu^2-\eps^{1/4}\Psi(t,y+S/\eps^{1/4})
              -\frac{\alpha\eps^{1/4}}{4}\cos(y+2S/\eps^{1/4}).
\end{equation}
In particular,
\[
 \|b_\nu-\nu\|_{C^1}\le C_T\eps^{1/4}
\]
for $|\nu|\le1$.

\smallskip

\noindent\emph{The linear boundary value problem.}
We now prove, for the linearized system $P' = LP$, the existence of a solution with 
the boundary conditions $Y(0)=a$ and $W(S)=c$.

We use the two norms
\[
 \|P\|_\eta=\sup_{0\le\tau\le S}e^{\eta\tau}|P(\tau)|,
 \qquad \eta\in\{0,\lambda\}.
\]

\begin{lemma}
For every continuous $R$ on $[0,S]$ and every $a,c\in\mathbb R$,
the problem
\[
 P'=LP+R,\qquad Y(0)=a,\qquad W(S)=c
\]
has a unique solution $P\in C^1([0,S];\mathbb R^2)$.
Moreover, uniformly in $S$,
\begin{equation}\label{eq:standing-linear}
 \|P\|_\eta\le C \Bigl( |a|+e^{\eta S}|c|+\|R\|_\eta \Bigr).
\end{equation}
\end{lemma}

\begin{proof}
Let $B_{a,c}$ denote the solution of $P'=LP$ with the mixed
boundary conditions $Y(0)=a$ and $W(S)=c$. It is given explicitly
by $B_{a,c}=(y,y')$, where
\[
 y(\tau)=\frac{a\cosh(\omega(S-\tau))
                  +(c/\omega)\sinh(\omega\tau)}
                 {\cosh(\omega S)}.
\]
It satisfies
\[
 |B_{a,c}(\tau)|\le
 C\big(|a|e^{-\omega\tau}+|c|e^{-\omega(S-\tau)}\big).
\]
A particular solution $P^0=(Y^0,W^0)$ is given by
\[
 \begin{aligned}
 W^0+\omega Y^0
 &=-\int_\tau^S e^{-\omega(s-\tau)}
                  (R_2+\omega R_1)(s)\,ds,\\
 W^0-\omega Y^0
 &=\int_0^\tau e^{-\omega(\tau-s)}
                  (R_2-\omega R_1)(s)\,ds .
 \end{aligned}
\]
Since $\eta<\omega$, we have
\[
 \|P^0\|_\eta\le C\|R\|_\eta .
\]
The particular solution $P^0$ solves $(P^0)'=LP^0+R$.
Adding a homogeneous solution gives
\[
 P=P^0+B_{a-Y^0(0),\,c-W^0(S)}.
\]
By construction, $P$ solves $P'=LP+R$ and satisfies
$Y(0)=a$ and $W(S)=c$. The homogeneous problem with zero
boundary data has only the zero solution, so $P$ is unique.
The bounds on the two terms give \eqref{eq:standing-linear}.
\end{proof}

\smallskip

\noindent\emph{The nonlinear boundary value problem.}
We now construct a nonlinear path that satisfies the boundary conditions at times $0$ and $S$.

\begin{lemma}
There exist $r_0,T_*,a_0,\nu_0>0$ such that, for all sufficiently
small $\varepsilon$, all $2\eps^{1/4}\le t\le T_*$ and all
$|a|\le a_0$, $|\nu|\le\nu_0$, the system \eqref{eq:standing-system}
has a unique solution on $[0,S]$ in the ball $\|P\|_0\le r_0$,
with $S=t/\eps^{1/4}$ and
\[
 Y(0)=a,\qquad U(S)=\nu.
\]
\end{lemma}

\begin{proof}
Given a continuous path $P=(Y,W)$ with $\|P\|_0\le r_0$,
let $\tilde P=(\tilde Y,\tilde W)$ be the solution of the
linear boundary value problem
\[
 \begin{aligned}
 \tilde P'(\tau) = L\tilde P(\tau)+N(\tau,P(\tau)),
 \qquad \tilde Y(0) = a,
 \qquad \tilde W(S)=b_\nu(Y(S)),
 \end{aligned}
\]
where $b_\nu$ is defined in \eqref{defibnu}.
For two input paths $P_1,P_2$, the difference of the
terminal values satisfies
\[
 e^{\eta S}|\tilde W_1(S)-\tilde W_2(S)|
 \le C_T\eps^{1/4}\|P_1-P_2\|_\eta,
 \qquad \eta\in\{0,\lambda\}.
\]
Together with \eqref{eq:standing-small} and
\eqref{eq:standing-linear}, this gives
\[
 \|\tilde P_1-\tilde P_2\|_\eta
 \le \gamma\|P_1-P_2\|_\eta,\qquad
 \gamma=C_T(r_0^2+T_*+\eps^{1/4}).
\]
The image of the zero path has sup norm bounded by
$C_T(|a|+|\nu|+\eps^{1/4})$.

We first take $r_0$ and $T_*$ small, then take $\eps^{1/4}$
small enough that $\gamma<1/2$. For $|a|\le a_0$ and
$|\nu|\le\nu_0$, with $a_0$, $\nu_0$ and $\eps^{1/4}$
sufficiently small, the image of the zero path has norm
at most $r_0/2$. Thus the map $P\mapsto\tilde P$ is a
contraction of the closed ball $\|P\|_0\le r_0$ into itself.

At its fixed point, $\tilde P=P$. Hence $P$ solves the
nonlinear equation with $Y(0)=a$ and $W(S)=b_\nu(Y(S))$.
The latter condition is equivalent to $U(S)=\nu$.
\end{proof}

\smallskip

\noindent\emph{Separation of the initial velocities.}
We now introduce the two paths $P_\pm$ corresponding to $a=\pm a_0$ with
the same $\nu$, and write 
$$
\Delta P=P_+-P_-.
$$
By linearity
of the linear boundary value problem and the contraction estimate,
\[
 \|\Delta P-B_{2a_0,0}\|_\lambda
 \le\gamma\|\Delta P\|_\lambda .
\]
Consequently
\[
 \|\Delta P\|_\lambda
 \le\frac{1}{1-\gamma}\|B_{2a_0,0}\|_\lambda
 \le\frac{C}{1-\gamma}a_0
\]
and
\[
 \|\Delta P-B_{2a_0,0}\|_\lambda
 \le\frac{C\gamma}{1-\gamma}a_0 .
\]
The second component of $B_{2a_0,0}(0)$ is
$-2a_0\omega\tanh(\omega S)$.
Since $S\ge2$, its absolute value is bounded from below by
$2a_0\omega\tanh(2\omega)$. Choosing $\gamma$ small enough
gives $|\Delta W(0)|\ge c a_0$. As $U-W=O(\eps^{1/4})$, for fixed
$a_0>0$ and sufficiently small $\eps^{1/4}$ we get
\[
 |\Delta U(0)|\ge c a_0,\qquad
 |\Delta Y(S)|\le C a_0 e^{-\lambda S}.
\]
The two initial positions are $\pm a_0$, so the spatial
factors in \eqref{eq:standing-data} coincide. The initial
velocities differ by at least $c a_0/\eps^{1/4}$ and both are
$\delta^{-1}+O(\eps^{-1/4})$. Between them
\[
 |M_q'(v)|=q c_q |v|(1+v^2)^{-q/2-1}
                \ge c\delta^{q+1}.
\]
Transport along the two characteristics therefore gives
\[
\begin{aligned}
 &|f_\varepsilon(t,x_+,v)-f_\varepsilon(t,x_-,v)|
 =(1+\alpha\delta\cos a_0)
       |M_q(V_+(0))-M_q(V_-(0))|\\
 &\quad\ge c a_0\frac{\delta^{q+1}}{\eps^{1/4}}
       =c a_0\delta^{q+1/2},
\end{aligned}
\]
where $x_\pm=Y_\pm(S)+S/\eps^{1/4}$ modulo $2\pi$.
This proves \eqref{eq:standing-concentration}.
\end{proof}


\subsection{End of the proof of Theorem~\ref{thm:standing-wave}}


\begingroup\emergencystretch=3em
We first consider $H^1$. For each velocity in the interval specified in
Lemma~\ref{lem:standing-concentration}, Cauchy--Schwarz
on the shorter arc between $x_-$ and $x_+$ gives
\[
\begin{aligned}
 c\delta^{q+1/2}
 &\le |f_\varepsilon(t,x_+,v)-f_\varepsilon(t,x_-,v)|
 \le {\rm dist}_{\mathbb T}(x_+,x_-)^{1/2}
       \|\partial_x f_\varepsilon(t,\cdot,v)\|_{L^2_x}\\
 &\le C e^{-\lambda t/(2\eps^{1/4})}
       \|\partial_x f_\varepsilon(t,\cdot,v)\|_{L^2_x}.
\end{aligned}
\]
\endgroup
Squaring and integrating over the interval of velocities
of length $2\nu_0/\eps^{1/4}$, we obtain
\[
 \|\partial_x f_\varepsilon(t)\|_{L^2_{x,v}}
 \ge c\delta^{q+1/4}e^{\lambda t/(2\eps^{1/4})} .
\]
In particular, this norm tends to infinity at every fixed
time $0<t\le T_*$.

More generally, for $1/2<\sigma\le1$ and
$0<\beta<\sigma-1/2$, the embedding
$H^\sigma(\mathbb T)\subset C^\beta(\mathbb T)$
on each velocity slice gives in the same way
\[
 \|f_\varepsilon(t)\|_{H^\sigma_{x,v}}
 \ge\|f_\varepsilon(t)\|_{L^2_v H^\sigma_x}
 \ge c_{\sigma,\beta}\delta^{q+1/4}e^{\beta\lambda t/\eps^{1/4}}.
\]
This tends to infinity for every fixed $0<t\le T_*$.
It already tends to infinity at
\[
 t=K\eps^{1/4}|\log\delta|
\]
provided $K>(q+1/4)/(\beta\lambda)$.

Finally, the maps
\[
 (x,v)\longmapsto(x,v\pm b_\varepsilon(t,x))
\]
preserve volume and have uniformly bounded first derivatives.
Composition with either map is therefore uniformly bounded on
$L^2$ and $H^1$, hence on $H^\sigma$ for $0<\sigma<1$
by interpolation. Since
\[
 f_\varepsilon(t,x,v)
 =(M_q+g_\varepsilon(t))(x,v-b_\varepsilon(t,x)),
\]
the same divergence holds for $g_\varepsilon$.
The case $\sigma>1$ follows from the $H^1$ estimate.


\end{document}